\documentclass[11pt,a4paper]{article}

\usepackage[a4paper,margin=2.5cm]{geometry}
\usepackage{graphicx}%
\usepackage{multirow}%
\usepackage{amsmath,amssymb,amsfonts}%
\usepackage{amsthm}%
\usepackage{mathrsfs}%
\usepackage[title]{appendix}%
\usepackage{xcolor}%
\usepackage{textcomp}%
\usepackage{booktabs}%
\usepackage{algorithm}%
\usepackage{algorithmicx}%
\usepackage{algpseudocode}%
\usepackage{listings}%
\usepackage{tabularray}%
\usepackage{float}%

\def\A{\mathcal{A}}

\def\uu{\mathbf{u}}
\def\vv{\mathbf{v}}

\theoremstyle{definition}
\newtheorem{definition}{Definition}
\newtheorem{corollary}[definition]{Corollary}
\newtheorem{remark}[definition]{Remark}
\newtheorem{example}[definition]{Example}

\theoremstyle{plain}
\newtheorem{theorem}[definition]{Theorem}
\newtheorem{proposition}[definition]{Proposition}
\newtheorem{lemma}[definition]{Lemma}

\newtheorem{conjecture}[definition]{Conjecture}

\usepackage[american]{babel}
\usepackage[utf8]{inputenc}
\usepackage[T1]{fontenc}
\usepackage{lmodern}

\usepackage{tikz}
\usetikzlibrary{decorations.pathmorphing}
\usetikzlibrary{decorations.markings}
\usetikzlibrary{hobby} 
\usetikzlibrary{arrows.meta} 
\usetikzlibrary{decorations.pathreplacing}
\usepackage{yhmath}
\usepackage{pgffor}
\usepackage{todonotes}

\newcommand{\sbullet}[1][0.6]{%
  \mathbin{\vcenter{\hbox{\scalebox{#1}{$\bullet$}}}}%
}

\usepackage[colorlinks=true,linkcolor=blue,citecolor=blue,urlcolor=blue]{hyperref}

\title{Critical exponent of infinite words coding $\beta$-integers associated with simple Parry numbers}

\author{%
Lubom\'ira Dvo\v r\'akov\'a\thanks{Department of Mathematics, Faculty of Nuclear Sciences and Physical Engineering, Czech Technical University in Prague, Czech Republic. E-mail: \texttt{lubomira.dvorakova@fjfi.cvut.cz}}
\and
Martina Moravcov\'a\thanks{Department of Mathematics, Faculty of Nuclear Sciences and Physical Engineering, Czech Technical University in Prague, Czech Republic. E-mail: \texttt{moravm32@fjfi.cvut.cz}}
}

\date{}

\begin{document}

\maketitle

\begin{abstract}
In combinatorics on words, the critical exponent of important classes of infinite words is an intensively studied object. 
In this work, we specifically focus on the critical and asymptotic critical exponents of simple Parry infinite words, which are words encoding distances between $\beta$-integers in numeration systems with a~real base $\beta$. 
We introduce a general algorithm for determining the critical and asymptotic critical exponents of these words, based on the properties of their bispecial factors and return words. 
The main contribution of this work consists in the proof of the equality between the critical and asymptotic critical exponents of every confluent simple Parry infinite word and in finding their common value.
Furthermore, we derive the asymptotic critical exponent of ternary simple Parry infinite words and determine the repetition threshold and asymptotic repetition threshold in the binary, ternary and general confluent cases.


\end{abstract}

\section{Introduction}
The critical exponent of infinite words has recently emerged as a subject of intensive research in theoretical computer science. While several major classes of infinite words have already been studied, the repetitive structure of many other infinite words is still unknown. In this work, we carry out a study of the critical and asymptotic critical exponents together with the repetition and asymptotic repetition thresholds of infinite words coding $\beta$-integers associated with simple Parry numbers. 

\hspace{\baselineskip}

First, let us introduce the essential notions related to repetitions in infinite words.
For a~positive integer $n$, the $n$-th power of a non-empty word $u$, denoted $u^n$, is a~concatenation of $n$ copies of $u$.
In other words, $u^n$ denotes the prefix of length $|u|n$ of the periodic infinite word $uuu \cdots = u^\omega$, where $|u|$ is the length of $u$. 
For example, consider the square $\texttt{bonbon} = (\texttt{bon})^2$, the cube $\texttt{blablabla}$\footnote{Meaningless or idle chatter.} $=(\texttt{bla})^3$ or the 4th power $\texttt{kukukuku}$\footnote{The sound of a cuckoo.} $= (\texttt{ku})^4$.
Besides integer powers, we can also define rational powers of non-empty words. 
Any prefix of length $k$ of the periodic infinite word $u^\omega$ can be written as $u^r$, where $r = \frac{k}{|u|} \in \mathbb{Q}$. 
For instance, the word $\texttt{kabelka}$\footnote{Handbag in Czech.} can be written in this formalism as $(\texttt{kabel})^{\frac{7}{5}}$.

The {\em critical exponent} $\mathrm{E}(\uu)$ of an infinite word $\uu = u_0u_1u_2 \cdots$ is defined as
\begin{equation*}
    \mathrm{E}(\uu) = \sup \{r \in \mathbb{Q} \ : \  u^r \text{ is a factor of } \uu \text{ for a non-empty word } u\} \,.
\end{equation*}
Its asymptotic version is called the {\em asymptotic critical exponent} $\mathrm{E}^*(\uu)$ and it was introduced by Cassaigne~\cite{Ca2008} under the name asymptotic index. It is defined as $\mathrm{E}^*(\uu) = +\infty$  if $\mathrm{E}(\uu) = +\infty$, otherwise as
\begin{equation*}
    \mathrm{E}^*(\uu) = \lim_{n \to \infty} \sup \{r \in \mathbb{Q} \ : \ u^r \text{ is a factor of } \uu \text{ for some word } u \text{ of length} \geq  n\} \,.
\end{equation*}
It is easily seen that $\mathrm{E}^*(\uu) \leq \mathrm{E}(\uu)$.

An important characteristic of a class $C$ of infinite words is the infimum of critical exponents and asymptotic critical exponents of infinite words from that class.
The {\em repetition threshold} $\mathrm{RT}(C)$ for the class $C$ is defined as
\begin{equation*}
    \mathrm{RT}(C) = \inf\{\mathrm{E}(\uu) \mid \uu \text{ belongs to the class } C\} \,.
\end{equation*}
Its asymptotic version is called the {\em asymptotic repetition threshold} $\mathrm{RT}^*(C)$ for the class $C$ and it is defined as
\begin{equation*}
    \mathrm{RT}^*(C) = \inf\{\mathrm{E}^*(\uu) \mid \uu \text{ belongs to the class } C\} \,.
\end{equation*}
It is readily seen that $\mathrm{RT}^*(C) \leq \mathrm{RT}(C)$. 

For the class $C$ of all $d$-ary infinite words, the repetition threshold and the asymptotic repetition threshold are usually denoted by $\mathrm{RT}(d)$ and $\mathrm{RT}^*(d)$. In 1912, Thue~\cite{Thue1912} proved that the Thue-Morse infinite word, i.e., the fixed point of the morphism $0 \mapsto 01$, $1 \mapsto 10$, has the critical exponent equal to 2. Since all binary infinite words contain squares, it follows that $\mathrm{RT}(2) = 2$ and the repetition threshold is reached for the Thue-Morse infinite word. In 1972, Dejean~\cite{Dejean1972} showed that $\mathrm{RT}(3) = \frac{7}{4}$ and conjectured that $\mathrm{RT}(4) = \frac{7}{5}$ and $\mathrm{RT}(d) = \frac{d}{d-1}$ for $d \geq 5$. This conjecture is now known as Dejean's theorem and it was proved through the efforts of many authors~\cite{Pansiot1984, MouOll1992, Carpi2007, CuRa2011, Rao2011}.

Especially since the completion of the proof of Dejean's theorem, much work has been done on determining the critical exponent and the repetition threshold of different classes of infinite words. In particular, the following classes of infinite words were examined: episturmian words~\cite{DvPe2024}, balanced words~\cite{DolceDP2023, DvOpPeSh2022, RSV19}, rich words~\cite{CuMoRa2020, CuMoPe2025} and words with given factor complexity~\cite{OlSh2024, Cu2026, ShSh2019}.

In this work, we focus on the study of the critical exponent and the asymptotic critical exponent of another class of infinite words called simple Parry infinite words.

\hspace{\baselineskip}

Parry infinite words are closely connected to non-standard numeration systems, in which a~real base $\beta > 1$ is used instead of an integer base. Every non-negative real number $x$ can be expressed using powers of the base $\beta$ in the form
\begin{equation*}
    x = \sum_{i=-\infty}^k x_i \beta^i, \quad \text{where } k \in \mathbb{Z},\ x_k \neq 0 \ \text{and}\ x_i \in \mathbb{N}\ \text{for all $i\leq k$}  \,.
\end{equation*}
For negative real numbers $x$, a minus sign is added. Such a representation of a real number can be obtained using the greedy algorithm, we then use a term {\em $\beta$-expansion}. Numbers whose $\beta$-expansion has a vanishing fractional part, i.e., numbers of the form $\pm \sum_{i=0}^k x_i \beta^i$, where $k \in \mathbb{N}$, are called {\em $\beta$-integers}. The set of $\beta$-integers $\mathbb{Z}_\beta$ is therefore an analogue of the set of integers $\mathbb{Z}$ for integer bases. If there are only finitely many different distances between consecutive $\beta$-integers, then these distances can be encoded with letters. The obtained infinite words are called {\em simple / non-simple Parry infinite words} and the base $\beta$ is called {\em simple / non-simple Parry number}.

Parry infinite words are widely studied in the field of combinatorics on words. They have been examined by many authors from different points of view~\cite{DoMa2015, MaPe2011, BaMa2009, BeMaPe2007, AmFrMaPe2006, BaKlPe2011, KlPe2009, Tu2015}. In this work, we focus on the study of simple Parry infinite words in terms of the (asymptotic) critical exponent and the (asymptotic) repetition threshold.

\hspace{\baselineskip}

In Section~\ref{sec: CoW}, we introduce the fundamental concepts of combinatorics on words and summarize known results with emphasis put on the fixed points of morphisms and the properties of the related incidence matrix. We present Parry infinite words in terms of fixed points of morphisms and reveal the relation between Parry and Pisot numbers. Besides that, we summarize known results on the critical exponent of non-simple Parry infinite words. 

In Section~\ref{sec: CE}, we recall an algorithm for the computation of the critical and asymptotic critical exponents based on the knowledge of bispecial factors and return words. We also recall a useful method for determining all bispecial factors in fixed points of morphisms.  

Section~\ref{sec: main} contains the main results. We determine the critical exponent and the asymptotic critical exponent for various subclasses of simple Parry infinite words. We start with the binary case, where we prove that the critical exponent and the asymptotic critical exponent are equal for each binary simple Parry infinite word and determine their common value. In addition, we find the repetition threshold for binary simple Parry infinite words. We continue with the ternary case, where we determine the asymptotic critical exponent for each ternary simple Parry infinite word, prove that the repetition threshold and asymptotic repetition threshold for ternary simple Parry infinite words are the same and determine their common value. Finally, we consider the whole class of confluent simple Parry infinite words. Using a careful study of the minimal polynomial of $\beta$ for ternary confluent words and a thorough application of generating functions for general confluent words, we show that the critical exponent and the asymptotic critical exponent are equal and determine their common value.

Section~\ref{sec: open problems} provides a summary and states open problems.

\section{Basic notions of combinatorics on words and known results}\label{sec: CoW}

\subsection{Preliminaries}\label{Section_Preliminaries}
An {\em alphabet} $\A$ is a finite set of symbols, called {\em letters}. A {\em word of length $n$} over $\A$ is a~sequence $u = u_0u_1 \cdots u_{n-1}$, where $u_i \in \A$ for every $i \in \{0, 1, \dots, n-1\}$. The length of the word $u$ is denoted $|u|$. The number of occurrences of the letter $j \in \A$ in the word $u$ is denoted $|u|_j$. The set of all finite words over $\A$ is denoted $\A^*$. This set together with the operation of concatenation forms a~monoid. Its neutral element is the {\em empty word} $\varepsilon$. We denote $\A^+ = \A^* \setminus \{\varepsilon\}$. An~{\em infinite word} over $\A$ is an infinite sequence $\uu = u_0u_1u_2 \cdots$, where $u_i \in \A$ for every $i \in \mathbb{N}$. Infinite words will be denoted by bold letters.

Let $u \in \A^*$, $u = xyz$ for some $x,y,z \in \A^*$. The word $x$ is called a~{\em prefix} of $u$, $z$ is called a~{\em suffix} of $u$ and $y$ is called a~{\em factor} of $u$.

Let $\uu$ be an infinite word over $\A$, $\uu = u_0u_1u_2 \cdots$. A word $y$ such that $y = u_iu_{i+1}u_{i+2} \cdots u_{j-1}$ for some $i, j \in \mathbb{N}$, $i \leq j$, is called a~{\em factor} of $\uu$. If $i=j$, then $y = \varepsilon$. If $i = 0$, then $y$ is called a~{\em prefix} of~$\uu$. The number $i$ is said to be an {\em occurrence} of the factor $y$ in the infinite word $\uu$. An occurrence of a~factor in a finite word is defined analogously. If each factor of $\uu$ has infinitely many occurrences in $\uu$, the infinite word $\uu$ is called {\em recurrent}. Moreover, if for each factor of~$\uu$ the distances between its consecutive occurrences in $\uu$ are bounded, the infinite word $\uu$ is called {\em uniformly recurrent}.
We denote by ${\mathcal L}(\uu)$ the set of all factors of $\uu$.

Let $u \in \A^*$, then $u^k = uu \cdots u$, where $k \in \mathbb{N}$, denotes a concatenation of $k$ copies of $u$ and is called the $k$-th power of $u$. Similarly, $u^{\omega} = uuu \cdots$ denotes an infinite concatenation of $u$. An infinite word $\uu$ over $\A$ is called {\em eventually periodic} if $\uu = vw^{\omega}$ for some $v \in \A^*$ and $w \in \A^+$. In particular, $\uu$ is called {\em periodic} if $v = \varepsilon$. Furthermore, $\uu$ is called {\em aperiodic} if $\uu$ is not eventually periodic. 

A~factor $w$ of an infinite word $\uu$ over $\A$ is called a~{\em left special factor} if $aw$, $bw$ are factors of $\uu$ for two distinct letters $a, b \in \A$. Analogously, we define a~{\em right special factor}. A factor is called {\em bispecial factor} if it is both left and right special factor. We say that an infinite word $\uu$ over $\A$ is {\em closed under reversal} if for each factor $w = w_0w_1 \cdots w_{n-1}$ of $\uu$ its {\em reversal} $w_{n-1} \cdots w_1w_0$ is also a factor of $\uu$. A~binary infinite word $\uu$ is called {\em Sturmian} if $\uu$ is closed under reversal and $\uu$ contains exactly one left special factor of every length.

Let $\uu$ be a recurrent infinite word over $\A$, $\uu = u_0u_1u_2 \cdots$, and let $w$ be a~factor of $\uu$.  Let $i, j \in \mathbb{N}$, $i < j$, be two consecutive occurrences of $w$ in $\uu$. Then the word $u_iu_{i+1}u_{i+2} \cdots u_{j-1}$ is called a~{\em return word} to $w$ in $\uu$. If $\uu$ is uniformly recurrent, the set of all return words to $w$ in $\uu$ is finite for each factor $w$. If $\uu$ is recurrent and the set of all return words to $w$ in $\uu$ is finite for each factor $w$, then $\uu$ is uniformly recurrent.

A~mapping $\varphi: \A^* \rightarrow \A^*$ satisfying for all $u, v \in \A^*$
\begin{equation*}
    \varphi(uv) = \varphi(u)\varphi(v)
\end{equation*}
is called a~{\em morphism}. Let $\uu$ be an~infinite word over $\A$, $\uu = u_0u_1u_2 \cdots$. The morphism may also be applied to infinite words as
\begin{equation*}
    \varphi(\uu) = \varphi(u_0u_1u_2 \cdots) = \varphi(u_0)\varphi(u_1)\varphi(u_2) \cdots \,.
\end{equation*}
An~infinite word $\uu$ is called a~{\em fixed point of the morphism} $\varphi$ if $\varphi(\uu) = \uu$. A morphism $\varphi$ is called {\em primitive} if there exists a positive integer $k$ such that for every pair of letters $a, b \in \A$, the letter $a$ occurs in the word $\varphi^k(b)$. If an infinite word $\uu$ is a fixed point of a primitive morphism, then $\uu$ is uniformly recurrent.

Consider a factor $w$ of $\varphi({\uu})$, where $\uu$ is an infinite word over $\mathcal A$. We say that $(w_1, w_2)$ is a \emph{synchronizing point} of $w$ with respect to $\varphi$ if $w=w_1w_2$ and for all $p,s \in {\mathcal L}(\varphi({\uu}))$ and $v \in {\mathcal L}({\uu})$ such that $\varphi(v)=pws$ there exists a factorization $v=v_1v_2$ of $v$ with $\varphi(v_1)=pw_1$ and $\varphi(v_2)=w_2s$. We write $w=w_1\sbullet w_2$.


\begin{example}
Let $\varphi: 0 \mapsto 001$, $1\mapsto 02$, $2 \mapsto 0$.
Consider its fixed point 
\begin{equation*}
    \uu = 0010010200100102001000100102 \cdots 
\end{equation*}
and its factor $w = 0010$. Then $w$ always occurs as a~factor of $\varphi(0)\varphi(0)$, $\varphi(0)\varphi(1)$ and $\varphi(0)\varphi(2)$. Consequently, $w = 001 \sbullet 0$.
\end{example}



\begin{definition}
Let $\uu$, $\vv$ be two distinct infinite words over $\{0, 1, \ldots, m-1\}$ for some $m \in \mathbb{N}$, $\uu = u_0u_1u_2 \cdots$ and $\vv = v_0v_1v_2 \cdots$. We say that $\uu$ is {\em lexicographically smaller (greater)} than $\vv$, we write $\uu \prec_{\text{lex}} \vv$ ($\uu \succ_{\text{lex}} \vv$), if for the smallest index $i\in \mathbb{N}$ such that $u_i \neq v_i$ holds $u_i < v_i$ ($u_i>v_i$). 
\end{definition}

\subsection{Incidence matrix and its properties}\label{S: incidence_matrix}

Let $\varphi:\A^* \rightarrow \A^*$ be a morphism. The {\em incidence matrix} $M_\varphi$ is a matrix associated with the morphism $\varphi$ and it is defined for every $i, j \in \A = \{0, 1, \dots, m-1\}$ as
\begin{equation*}
    [M_\varphi]_{ij} = |\varphi(j)|_i \,.
\end{equation*}
The morphism $\varphi$ is primitive if the incidence matrix $M_\varphi$ is primitive, i.e., there exists $k \in \mathbb{N}$ such that $M_\varphi^k$ is a~positive matrix.

Let $u \in \A^*$. The {\em Parikh vector} $\vec{u}$ is a vector whose $i$-th component is equal to $|u|_i$. When multiplying the Parikh vector $\vec{u}$ by the incidence matrix $M_\varphi$, we obtain the Parikh vector $\overrightarrow{\varphi(u)}$, i.e.,
\begin{equation*}
    \overrightarrow{\varphi(u)} = M_\varphi \vec{u} \,.
\end{equation*}
Then it holds true that
\begin{equation*}
    |\varphi(u)| = \vec 1\hspace{0.02cm}^T M_\varphi \vec{u} \,.
\end{equation*}
In particular, for all $n \in \mathbb N$,
\begin{equation*}
    |\varphi^n(0)| = \vec 1\hspace{0.02cm}^T M_\varphi^n \vec{e}_1 \,,
\end{equation*}
where $\vec 1\hspace{0.02cm}^T=(1,1,\ldots, 1)$ and $\vec e_1\hspace{0.005cm}^T=(1,0,\ldots, 0)$.

\subsection{Parry numbers and Parry infinite words}\label{sec:Parry}
As mentioned in the introduction, Parry infinite words code distances between consecutive $\beta$-integers, where $\beta$-integers generalize the notion of integers to numeration systems with a real base $\beta>1$. In the sequel, we recall only the results needed for the definition of Parry numbers and Parry infinite words. For a~detailed introduction to $\beta$-integers and Parry infinite words, see~\cite{DvMo2025}.

\subsubsection{Rényi expansion of unity}

Consider the transformation $T_\beta:
[0,1]\rightarrow [0,1)$ defined as
\begin{equation}\label{T_beta}
T_{\beta}(x)=\{\beta x\}= \beta x - \lfloor \beta x \rfloor\,.
\end{equation}


\begin{definition}[\cite{Re1957}]\label{def:Renyi_rozvoj1}
Let $\beta \in \mathbb R, \ \beta>1$. Then the {\em Rényi expansion of unity}
in the base $\beta$ is defined as
\begin{equation}\label{d_beta_1}
d_{\beta}(1)=t_1t_2t_3\cdots, \quad \mbox{where} \quad t_i:=\lfloor
\beta T_{\beta}^{i-1}(1)\rfloor. 
\end{equation}
\end{definition}

\begin{definition}
A real number $\beta>1$ which has an eventually periodic Rényi expansion of unity is called a~{\em Parry number}. If the expansion $d_\beta(1)$ is finite, then $\beta$ is a~{\em simple Parry number}. If the expansion $d_\beta(1)$ is infinite, then $\beta$ is a~{\em non-simple Parry number}.
\end{definition}

\subsubsection{Parry infinite words as fixed points of morphisms}
Fabre~\cite{Fa1995} noticed that the infinite words $\uu_\beta$ coding non-negative $\beta$-integers for Parry bases $\beta$ are fixed points of morphisms.

More precisely, if $\beta$ is a~simple Parry number, i.e., $d_\beta(1) =t_1t_2\cdots
t_m$ for $m\in \mathbb N, m\geq 2$, then $\uu_\beta$ is the fixed point of the morphism $\varphi$ defined over the alphabet $\{0, 1, \dots,
m-1\}$ in the following way
\begin{equation}\label{subst1general}
\begin{array}{rcl}
\varphi(0)&=&0^{t_1}1\,, \\
\varphi(1)&=&0^{t_2}2\,, \\
&\vdots &\\
\varphi(m-2)&=&0^{t_{m-1}}(m-1)\,,\\
\varphi(m-1)&=&0^{t_m}\,.
\end{array}
\end{equation}
The infinite word $\uu_\beta$ is called a~{\em simple Parry infinite word}.

\hspace{\baselineskip}

Similarly, let $\beta$ be a~non-simple Parry number, i.e., let $m,r\in \mathbb N, m\geq 1, r\geq 1$, be minimum such that $d_\beta(1)=t_1t_2\cdots t_m(t_{m+1}\cdots t_{m+r})^{\omega}$, then $\uu_\beta$ is the fixed point of the morphism $\varphi$ defined over the alphabet $\{0, 1, \dots, m+r-1\}$ as follows 
\begin{equation}\label{subst2general}
\begin{array}{rcl}
\varphi(0)&=&0^{t_1}1\,, \\
\varphi(1)&=&0^{t_2}2\,, \\
&\vdots& \\
\varphi(m-1)&=&0^{t_m}m\,, \\
&\vdots& \\
\varphi(m+r-2)&=&0^{t_{m+r-1}}(m+r-1)\,,\\
\varphi(m+r-1)&=&0^{t_{m+r}}m\,.
\end{array}
\end{equation}
In this case, the infinite word $\uu_\beta$ is called a~{\em non-simple Parry infinite word}.


\subsubsection{Parry and Pisot numbers}\label{S: Pisot_Parry}
A {\em Pisot number} is a real algebraic integer~\footnote{An algebraic integer is a root of a monic polynomial with integer coefficients.} greater than 1, all of whose conjugates are less than 1 in absolute value. Schmidt~\cite{Schmidt1980} proved that if $\beta$ is a~Pisot number, then $\beta$ is a~Parry number. It also follows from his work that if $\beta$ is associated with a~binary Parry infinite word, then $\beta$ is a~Pisot number.
Bassino~\cite{Bassino2002} showed that if $\beta$ is associated with a ternary simple Parry infinite word, then $\beta$ is a~Pisot number.

Brauer~\cite{Bra1951} introduced the following sufficient condition for an algebraic integer to be Pisot: If a monic polynomial $p(x) = x^m-a_{m-1}x^{m-1} -\cdots - a_1 x - a_0$ with integer coefficients satisfies inequalities $a_{m-1}\geq a_{m-2}\geq \cdots  \geq a_1 \geq a_0>0$, then all roots but one lie inside a unit circle and one root, say $\beta$, is real and larger than 1. Hence, $\beta$ is a Pisot number. Moreover, $p(x)$ is the minimal polynomial of $\beta$, hence all roots are distinct.

Following~\cite{Lothaire} (Chapter 7 Numeration systems), the properties of Parry and Pisot numbers are related to the eigenvalues of the incidence matrix $M_\varphi$, where $\varphi$ is the morphism fixing a~simple Parry infinite word, see~\eqref{subst1general} or a non-simple Parry infinite word, see~\eqref{subst2general}.
If $\beta$ is a Parry number, then for each eigenvalue $\lambda$ of $M_\varphi$, $\lambda \not =\beta$, we have $|\lambda|<\beta$.
Moreover, $\beta$ is a Pisot number if and only if for each eigenvalue $\lambda$ of $M_\varphi$, $\lambda \not =\beta$, we have $|\lambda|<1$.

\section{Critical exponent and its asymptotic version}\label{sec: CE}
The (asymptotic) critical exponent of an infinite word was already defined in the introduction.
In this section, we recall a~handy way of its computation, based on the knowledge of bispecial factors and their return words. 
Therefore, we also focus on a~method developed by Klouda~\cite{Klouda2012} for determining bispecial factors in fixed points of morphisms and we introduce useful observations concerning return words in simple Parry infinite words. 


To compute the (asymptotic) critical exponent of a uniformly recurrent aperiodic infinite word, it suffices to know bispecial factors and their shortest return words.

\begin{theorem}[\cite{DolceDP2023}, Theorem 3]\label{thm:FormulaForE}
Let $\uu$ be a uniformly recurrent aperiodic infinite word.
Let $(b_n)_{n\in\mathbb N}$ be the sequence of all bispecial factors in $\mathbf u$ ordered by length.
For every $n \in \mathbb N$, let $r_n$ be the shortest return word to the bispecial factor $b_n$ in $\mathbf u$.
Then
\begin{equation*}
    \mathrm{E}(\uu) = 1 + \sup_{n \in \mathbb{N}} \frac{|b_n|}{|r_n|} \quad \text{and} \quad \mathrm{E}^*(\uu) = 1 + \limsup_{n \to +\infty} \frac{|b_n|}{|r_n|} \,.
\end{equation*}
\end{theorem}


\subsection{Critical exponent of non-simple Parry infinite words}
The critical exponent of non-simple Parry infinite words, fixed points of the morphism $\varphi$ defined in \eqref{subst2general}, was studied in~\cite{BaKlPe2011}.
Bispecial factors and their shortest return words were described and formulae for the critical and asymptotic critical exponents were obtained under some additional assumptions. 
To recall the main theorem, let us denote $t=\min\{t_m, t_{m+r}\}$ and $\{0,z\}$ the set of left extensions of $0^t m$.

\begin{definition}
Let $n \in \mathbb{N}$ and write $n = \ell m + k$ with $0 \le k < m$.
We define
\begin{equation*}
z^{(n)} =
\begin{cases}
\varepsilon, & n < m; \\
\varphi^k(0^t m)\varphi^{m+k}(0^t m)\cdots \varphi^{(\ell-1)m+k}(0^t m), & n \ge m \text{ and } r\ \text{divides}\ z; \\
\varphi^{n-m}(0^t {m}), & \text{otherwise}.
\end{cases}
\end{equation*}
\end{definition}

\begin{theorem}[\cite{BaKlPe2011}, Theorem~17]
Let $\uu_\beta$ be a~non-simple Parry infinite word, i.e., the fixed point of the morphism $\varphi$ defined in~\eqref{subst2general}.
If $t_{1} \ge 4$, or if $t_{1} = 3$ and $r$ does not divide $z$, 
then the critical exponent satisfies
\begin{equation*}
\mathrm{E}(\uu_\beta) = \sup
\left\{ t_1 + \frac{|z^{(n)}| + |\varphi^{n}(1)| - 1}{|\varphi^{n}(0)|} \ : \ \, n \in \mathbb{N} \right\} \,.
\end{equation*}

The asymptotic critical exponent equals
\begin{equation*}
\mathrm{E}^*(\uu_\beta) =
\begin{cases}
\beta +\frac{1}{\beta^m -1}(t + \Delta_{m}), & \text{if $r$ divides $z$}; \\
\beta +\frac{1}{\beta^m}(t + \Delta_{m}), & \text{otherwise},
\end{cases}
\end{equation*}
where $\Delta_{m}= \sum_{i=1}^{\infty}\frac{t_{i+m}}{{\beta}^{i}}\,.$
\end{theorem}

\subsection{Description of bispecial factors}\label{S: description_of_BS}

To describe the structure of all bispecial factors, we use a method by Klouda~\cite{Klouda2012}. This method works for fixed points of primitive injective non-pushy morphisms. 
This is the case for all simple Parry infinite words.

The method does not deal directly with bispecial factors, but with bispecial triplets. In the case of a simple Parry infinite word $\uu$, the \textit{bispecial triplets} are of the form
\begin{equation*}
(\{a,b\}, w, \{c,d\}) \,,
\end{equation*}
where the left prolongations $a,b$ are letters from $\{0,1,\dots, m-1\}$ and the right prolongations are $c,d \in \{0, 1, \dots, m-2, (m-1)0 \}$ with $a\not =b, c\not =d$, and either both $awc$ and $bwd$ or both $awd$ and $bwc$ are factors of $\uu$.
Obviously, each bispecial factor is the middle element of a bispecial triplet. We say that the bispecial factor is \textit{associated} with the bispecial triplet. A~bispecial factor may be associated with more than one bispecial triplet if it has more than two left or two right prolongations.

Klouda describes a mapping that maps one bispecial triplet to another such that all bispecial triplets are obtained by repeated application of the mapping to a~finite set of \textit{initial} bispecial triplets.

The mapping, in the paper called $f$\textit{-image}, is defined as follows: The $f$-image of a~bispecial triplet $(\{a,b\}, w, \{c,d\})$ is the bispecial triplet $(\{a',b'\}, u_1\varphi(w)u_2, \{c',d'\})$, where $u_1$ is the largest common suffix of $\varphi(a)$ and $\varphi(b)$, $a'u_1$ is a suffix of $\varphi(a)$ and $b'u_1$ is a suffix of $\varphi(b)$, similarly, $u_2$ is the largest common prefix of $\varphi(c)$ and $\varphi(d)$, $u_2c'$ is a prefix of $\varphi(c)$ and $u_2d'$ is a prefix of $\varphi(d)$. 

The initial bispecial triplets are bispecial triplets $(\{a,b\}, w, \{c,d\})$, where the bispecial factor $w$ does not have synchronizing points.

In the simple Parry case, any factor containing a non-zero letter or containing the block $ 0^{t_1+t_m}$ has a synchronizing point. The list of bispecial factors without a synchronizing point is
\begin{equation*}
    \varepsilon, 0, 0^2, \dots, 0^{t_1+t_m-2}, 0^{t_1+t_m-1}.
\end{equation*}

\begin{example}\label{Ex: BS_triplet}
Let $\varphi: 0 \mapsto 01, \ 1\mapsto 2, \ 2\mapsto 0$.
Consider its fixed point 
$$\uu=0120010120120012001012001012\cdots$$
The initial bispecial triplets are given below
$$\begin{array}{rcl}
 T_1&=&(\{0,1\}, \varepsilon, \{0,1\});\\
 T_2&=&(\{0,1\}, \varepsilon, \{0,20\});\\
 T_3&=&(\{0,1\}, \varepsilon, \{1, 20\});\\
 T_4&=&(\{0, 2\}, \varepsilon, \{0,1\});\\
 T_5&=&(\{1, 2\}, \varepsilon, \{0,20\});\\
 T_6&=&(\{0,2\}, 0, \{0,1\});\\
 T_7&=&(\{1,2\}, 0, \{0,1\}).
\end{array}
$$
It is easy to see that $f(T_1)=f(T_3)=T_5, \ f(T_2)=T_7, \ f(T_4)=T_2, \ f(T_5)=T_6$. Consequently, if we want to get all non-empty bispecial factors of $\uu$, it suffices to consider $f^n(T_6)$ and $f^n(T_7)$ for all $n \in \mathbb N$. Moreover, the bispecial factor associated with $f^n(T_6)$ and $f^n(T_7)$ is the same for each $n\in \mathbb N$. 
Consequently, we deduce that every non-empty bispecial factor of $\uu$ is equal to $b_n$ for some $n\in \mathbb N$, where 
$$b_{2k+1}=\varphi^{2k+1}(0)\varphi^{2k-1}(0)\cdots \varphi(0)\,;$$
$$b_{2k}=\varphi^{2k}(0)\varphi^{2k-2}(0)\cdots \varphi^2(0)0\,.$$

\end{example}

\subsection{Description of return words}\label{S: description_of_retwords}
In order to compute the (asymptotic) critical exponent, it is necessary to know the shortest return words to bispecial factors, see Theorem~\ref{thm:FormulaForE}. 
We state two useful lemmata, the first one concerns the return words to bispecial factors with exactly two left and two right extensions, the second one concerns the return words to $\varphi^n(0^k)$, where $\varphi$ is the morphism fixing a~simple Parry infinite word $\uu_\beta$ defined in~\eqref{subst1general}.

For words $r$ and $s$, we write $\vec r\le \vec{s}$ if the $i$-th component of $\vec{r}$ is less than or equal to the $i$-th component of $\vec s$ for all $i$. By the {\it shortest return word}, we refer to the return word with the minimum Parikh vector.

The following lemma is an adapted version of Proposition 11 from \cite{DvMoOch2026}.

\begin{lemma}\label{lem:retwords}
If a bispecial factor $w$ in a simple Parry infinite word $\uu_\beta$ is associated with a~bispecial triplet $(\{a,b\}, u_1\varphi(v)u_2, \{c,d\})$, where $u_1$ is the largest common suffix of $\varphi(a)$ and $\varphi(b)$ and $u_2$ is the largest common prefix of $\varphi(c)$ and $\varphi(d)$, and $\varphi(v)$ has the synchronizing points $\sbullet \varphi(v)\sbullet$ and $v$ has only two left and two right extensions, then the return words to $w$ are the same as the images by $\varphi$ of return words to~$v$.

In particular, if $r$ is a return word to $v$ such that $\vec r\le \vec s$ for any return word $s$ to $v$, then ${\varphi{(r)}}$ is the shortest return word to $w$.
\end{lemma}

\begin{proof}
In the case of simple Parry infinite words, the images of letters end in different letters, consequently, $u_1=\varepsilon$.
Let $z$ be a return word to $w=\varphi(v)u_2$, i.e., there exists a~factor $x$ of $\uu_\beta$ such that $\varphi(v)u_2$ occurs twice in $x$, as a prefix and a suffix and
$$x=\underbrace{\varphi(v)u_2\cdots}_{z}\varphi(v)u_2.$$
Since $v$ has only two left and two right extensions, using the definition of bispecial triplet, $\varphi(v)$ is always followed by $u_2$, hence $\varphi(v)$ occurs only twice in $x=\varphi(v)u_2\cdots \varphi(v)u_2$.
Knowing the synchronizing points $x=\sbullet{\varphi(v)}\sbullet u_2\cdots \sbullet \varphi(v)\sbullet u_2$ and by the injectivity of $\varphi$, there exists a unique return word $r$ to $v$ such that $x=\varphi(v)u_2\cdots \varphi(v)u_2=\varphi(r)\varphi(v)u_2$. Consequently, $z=\varphi(r)$.

The second statement is then obvious. 
\end{proof}

\begin{lemma}\label{lem:zero_block}
The shortest return word to $\varphi^n(0^k)$ in a simple Parry infinite word $\uu_\beta$, for $k\in\{0,1,\dots, t_1+t_m-1\}$, equals $\varphi^n(0)$ for each $n\in \mathbb N$.
\end{lemma}

\begin{proof}
The statement evidently holds for $n=0$ since $0$ is the shortest return word to $0^k$.
Assume it holds for $n$ and consider $n+1$.
The factor $\varphi^{n+1}(0^{k+1})$ occurs in $\uu_\beta$, it has $\varphi^{n+1}(0^k)$ as both a~prefix and a~suffix. Consequently, $\varphi^{n+1}(0)$ is a return word or a~concatenation of return words to $\varphi^{n+1}(0^k)$. Denote $v=\varphi^n(0^k)$ and $r=\varphi^n(0)$. Assume $\varphi(v)=\varphi^{n+1}(0^k)$ has a shorter return word $z$ than $\varphi(r)$ to $\varphi(v)$. The synchronizing points are $\sbullet \varphi(v)\sbullet$. Then
$$\underbrace{\varphi(v)\cdots}_{z}\varphi(v)\,.$$
By the injectivity of $\varphi$, there exists a unique return word $s$ to $v$ such that $\varphi(v)\cdots \varphi(v)=\varphi(s)\varphi(v)$. Since $z=\varphi(s)$ is shorter than $\varphi(r)$, this is a contradiction with the assumption that $r$ is the shortest return word to $v$.

Consequently, $\varphi(r)=\varphi^{n+1}(0)$ is the shortest return word to $\varphi(v)=\varphi^{n+1}(0^k)$.
\end{proof}

\section{Critical exponent of simple Parry infinite words}\label{sec: main}

In this section, we determine the critical exponent and the asymptotic critical exponent for various subclasses of simple Parry infinite words. We start with the binary case, prove that the critical exponent and the asymptotic critical exponent are equal for each binary simple Parry infinite word, determine their common value and find the repetition threshold for binary simple Parry infinite words. We continue with the ternary case, where we determine the asymptotic critical exponent for each ternary simple Parry infinite word, compute the critical exponent for a particular ternary simple Parry infinite word (but the same method is universal and it would work for any choice of parameters) and prove that the repetition threshold and the asymptotic repetition threshold for ternary simple Parry infinite words are the same and they are reached for this particular infinite word. Finally, we consider the whole class of confluent simple Parry infinite words. Using a careful study of the minimal polynomial of $\beta$ for ternary confluent words and a thorough application of generating functions for general confluent words, we show that the critical exponent and the asymptotic critical exponent are equal and determine their value.

Simple Parry infinite words are uniformly recurrent and aperiodic, thus, when investigating the critical exponent and the asymptotic critical exponent, it is possible to use Theorem~\ref{thm:FormulaForE}. Therefore, it is essential to determine the form of bispecial factors and return words for each examined subclass of simple Parry infinite words.

\subsection{Critical exponent of binary simple Parry infinite words}\label{S: SP2_CE}

A~{\em binary simple Parry infinite word} $\uu_\beta = \uu_\beta(p, q)$ is a fixed point of the morphism
\begin{equation}
\begin{array}{rcl}
    \varphi(0) &=& 0^p 1 \,, \\
    \varphi(1) &=& 0^q \,,
\end{array}
\label{eq: SP2_definition}
\end{equation}
where $p, q \in \mathbb{N}$, $1 \leq q \leq p$. The form is derived from the general case~\eqref{subst1general} and the conditions on parameters come from the Rényi expansion of unity, see Definition~\ref{def:Renyi_rozvoj1}. For $q=1$, it is a subclass of Sturmian words. The critical exponent of Sturmian words is known, see~\cite{CaDeLu00}.

\subsubsection{Bispecial factors and return words}\label{SS: SP2_bispecial_factors_return_words}

Let $(b_n)_{n \in \mathbb{N}}$ be the sequence of all bispecial factors in $\uu_\beta$ ordered by length. For every $n \in \mathbb{N}$, let $r_n$ be the shortest return word to the bispecial factor $b_n$ in $\uu_\beta$.
By Theorem~\ref{thm:FormulaForE}, the (asymptotic) critical exponent can be computed as
\begin{equation*}
    \mathrm{E}^*(\uu_\beta) = 1 + \limsup_{n \to +\infty} \frac{|b_n|}{|r_n|}\quad \text{and}\quad  \mathrm{E}(\uu_\beta) = 1 + \sup_{n \in \mathbb{N}} \frac{|b_n|}{|r_n|} \,.
\end{equation*}

Different bispecial factors can have the same shortest return word. Therefore, for every return word, it suffices to consider only the longest bispecial factor to this return word. In Section~\ref{S: description_of_BS}, we introduced a method developed by Klouda~\cite{Klouda2012}. Using this method, we can describe the structure of all bispecial factors in  $\uu_\beta$. Then, using Lemma~\ref{lem:retwords} and Lemma~\ref{lem:zero_block}, we can determine the structure of all shortest return words to those bispecial factors. Moreover, we can identify the longest bispecial factor to each shortest return word.

Every non-empty bispecial factor in $\uu_\beta$ can be written as
\begin{equation*}
    b_n^{(k)} = \varphi^n(0^k)\varphi^{n-1}(0^p) \cdots \varphi(0^p)0^p \,,
\end{equation*}
where $n \in \mathbb{N}$ and $k \in \{1, \dots, p+q-1\}$. By Lemmata~\ref{lem:retwords} and~\ref{lem:zero_block}, the shortest return word to the bispecial factor $b_n^{(k)}$ is then
\begin{equation*}
    r_n^{(k)} = \varphi^n(0) \,.
\end{equation*}

Let $(b_n^*)_{n \in \mathbb{N}}$ be the sequence of longest bispecial factors having the shortest return word equal to $r_n^* = \varphi^n(0)$ in $\uu_\beta$. For every $n \in \mathbb{N}$, the longest bispecial factor is
\begin{equation*}
    b_n^* = \varphi^n(0^{p+q-1})\varphi^{n-1}(0^p) \cdots \varphi(0^p)0^p \,,
\end{equation*}
and its length equals
\begin{align*}
    |b_n^*| &= (p+q-1) |\varphi^n(0)| + p |\varphi^{n-1}(0)| + \dots + p |\varphi(0)| + p |0| \,.
\end{align*}
For every $n \in \mathbb{N}$, the length of the shortest return word $r_n^*$ to the bispecial factor $b_n^*$ is
\begin{equation*}
    |r_n^*| = |\varphi^n(0)| \,.
\end{equation*}

\subsubsection{Lengths of bispecial factors and return words}

The Rényi expansion of unity corresponding to the binary simple Parry infinite word $\uu_\beta$ has the form
\begin{equation*}
    d_\beta(1) = pq\,,\ \text{i.e.}, \  1 = \frac{p}{\beta} + \frac{q}{\beta^2}\,.
\end{equation*}

The incidence matrix $M_\varphi= \begin{pmatrix}
        p & q \\
        1 & 0
    \end{pmatrix}$
has the characteristic polynomial $$p_{M_\varphi}(x) = x^2 - px - q\,.$$
$M_\varphi$ has two real eigenvalues: $\beta>1$ and $\lambda$, where $|\lambda|<1$, i.e., $|\lambda| < \beta$, see Section~\ref{S: Pisot_Parry}.

Using the Cayley-Hamilton theorem, the matrix $M_\varphi$ is a root of its characteristic polynomial, thus
\begin{equation*}
    M_\varphi^2 = p M_\varphi + q I\,.
\end{equation*}
Denote $a_n=|\varphi^n(0)|$.
By Section~\ref{S: incidence_matrix}, we have $|\varphi^n(0)|=\vec{1}^{\hspace{0.03cm} T} M_\varphi^n \vec e_1$, consequently, we get a recurrence relation for $(a_n)_{n \in \mathbb N}$
\begin{equation*}
    a_{n+2} =  p a_{n+1} + q a_n \quad \text{for } n \in \mathbb{N}
\end{equation*}
with initial conditions $a_0 = 1$, $a_1 = p+1$.
Using the standard method for solving linear recurrence relations with constant coefficients, we obtain
\begin{equation*}
    a_n = A \beta^n + B \lambda^n \quad \text{for } n \in \mathbb{N},
\end{equation*}
$$
A = \frac{\beta + 1}{\beta - \lambda} \quad \text{and} \quad 
B = \frac{\lambda + 1}{\lambda - \beta}\,.$$


Using the notation $a_n$, we can rewrite the length of the longest bispecial factor $b_n^*$ and the length of the shortest return word $r_n^*$ to the bispecial factor $b_n^*$. For every $n \in \mathbb{N}$, it holds true that
\begin{align*}
    |b_n^*| &= (p+q-1) a_n + p a_{n-1} + \dots + p a_1 + p a_0 \,,
\end{align*}
and
\begin{equation*}
    |r_n^*| = a_n \,.
\end{equation*}

\subsubsection{Asymptotic critical exponent and critical exponent}

First, let us compute the limit $$\lim\limits_{n \to +\infty} \frac{|b_n^*|}{|r_n^*|}.$$

\begin{lemma}\label{lem: SP2_limit_bn_rn}
Let $\uu_\beta = \uu_\beta(p, q)$ be the binary simple Parry infinite word defined in~\eqref{eq: SP2_definition}.
It holds true that
\begin{equation*}
    \lim_{n \to +\infty} \frac{|b_n^*|}{|r_n^*|} = p+q-1 + \frac{p}{\beta - 1} \,.
\end{equation*}
\end{lemma}

\begin{proof}
We start with the simplification of $\frac{|b_n^*|}{|r_n^*|}$.
{ \allowdisplaybreaks
\begin{align*}
    \frac{|b_n^*|}{|r_n^*|} &=\frac{(p+q-1) a_n + p a_{n-1} + \dots + p a_1 + p a_0}{a_n} =  p+q-1 + p \ \frac{\sum\limits_{k=0}^{n-1} a_k}{a_n}=\\
    &=  p+q-1 + p \ \frac{\sum\limits_{k=0}^{n-1} A \beta^k + B \lambda^k}{A \beta^n + B \lambda^n} =  p+q-1 + p \ \frac{A \frac{\beta^n - 1}{\beta - 1} + B \frac{\lambda^n - 1}{\lambda - 1}}{A \beta^n + B \lambda^n}\,.
    \\
\end{align*}
}

Using the inequalities $|\lambda|<\beta$ and $\beta>1$, we obtain
\begin{equation*}
    \lim_{n \to +\infty} \frac{|b_n^*|}{|r_n^*|} = p+q-1 + \frac{p}{\beta - 1}\,.
\end{equation*}
\end{proof}

Now, we can compute the asymptotic critical exponent $\mathrm{E}^*(\uu_\beta)$.

\begin{proposition}
Let $\uu_\beta = \uu_\beta(p, q)$ be the binary simple Parry infinite word defined in~\eqref{eq: SP2_definition}.
The asymptotic critical exponent of $\uu_\beta$ is
\begin{equation*}
    \mathrm{E}^*(\uu_\beta) = p+q + \frac{p}{\beta - 1} \,.
\end{equation*}
\end{proposition}

\begin{proof}
By Theorem~\ref{thm:FormulaForE} and Section~\ref{SS: SP2_bispecial_factors_return_words}, the asymptotic critical exponent can be computed as
\begin{equation*}
    \mathrm{E}^*(\uu_\beta) = 1 + \limsup_{n \to +\infty} \frac{|b_n|}{|r_n|} = 1 + \limsup_{n \to +\infty} \frac{|b_n^*|}{|r_n^*|} \,.
\end{equation*}
Subsequently, by Lemma~\ref{lem: SP2_limit_bn_rn}, the asymptotic critical exponent is
\begin{equation*}
    \mathrm{E}^*(\uu_\beta) = 1 + \limsup_{n \to +\infty} \frac{|b_n^*|}{|r_n^*|} = 1 + \lim_{n \to +\infty} \frac{|b_n^*|}{|r_n^*|} =p+q + \frac{p}{\beta - 1}\,.
\end{equation*}
\end{proof}

\begin{theorem}\label{thm: SP2_CE}
Let $\uu_\beta = \uu_\beta(p, q)$ be a binary simple Parry infinite word defined in~\eqref{eq: SP2_definition}.
The critical exponent of $\uu_\beta$ is equal to the asymptotic critical exponent of $\uu_\beta$, 
\begin{equation*}
    \mathrm{E}(\uu_\beta) = \mathrm{E}^*(\uu_\beta) = p+q + \frac{p}{\beta - 1} \,,
\end{equation*}
where $\beta$ is the largest root of the equation $x^2=px+q$.
\end{theorem}


\begin{proof}
By Theorem~\ref{thm:FormulaForE} and Section~\ref{SS: SP2_bispecial_factors_return_words}, the critical exponent can be computed as
\begin{equation*}
    \mathrm{E}(\uu_\beta) = 1 + \sup_{n \in \mathbb{N}} \frac{|b_n|}{|r_n|} = 1 + \sup_{n \in \mathbb{N}} \frac{|b_n^*|}{|r_n^*|} \,.
\end{equation*}

To prove that the critical exponent $\mathrm{E}(\uu_\beta)$ is equal to the asymptotic critical exponent $\mathrm{E}^*(\uu_\beta)$, it has to be shown that for every $n \in \mathbb{N}$, the following inequality holds true
\begin{equation*}
    1 + \frac{|b_n^*|}{|r_n^*|} \leq \mathrm{E}^*(\uu_\beta) = p+q + \frac{p}{\beta - 1} \,.
\end{equation*}
By the proof of Lemma~\ref{lem: SP2_limit_bn_rn}, we already know that
\begin{equation*}
    \frac{|b_n^*|}{|r_n^*|} = p+q-1 + p\ \frac{A \frac{\beta^n - 1}{\beta - 1} + B \frac{\lambda^n - 1}{\lambda - 1}}{A \beta^n + B \lambda^n} \,.
\end{equation*}
Hence, it remains to verify that
\begin{equation*}
    \frac{A \frac{\beta^n - 1}{\beta - 1} + B \frac{\lambda^n - 1}{\lambda - 1}}{A \beta^n + B \lambda^n} \leq \frac{1}{\beta-1} \,.
\end{equation*}
Using $\lambda + 1 > 0$, $\beta - \lambda >0$, $1 - \lambda > 0$ and $\beta - 1 > 0$, we can rewrite this inequality as
\begin{align*}
    (\beta - 1) A \frac{\beta^n - 1}{\beta - 1} + (\beta - 1) B \frac{\lambda^n - 1}{\lambda - 1} &\leq A \beta^n + B \lambda^n \\
    (\beta - 1) \frac{\beta + 1}{\beta - \lambda} \frac{\beta^n - 1}{\beta - 1} + (\beta - 1) \frac{\lambda + 1}{\lambda - \beta} \frac{\lambda^n - 1}{\lambda - 1} &\leq \frac{\beta + 1}{\beta - \lambda} \beta^n + \frac{\lambda + 1}{\lambda - \beta} \lambda^n \\
    \frac{\beta + 1}{\beta - \lambda} \beta^n - \frac{\beta + 1}{\beta - \lambda} + \frac{\beta - 1}{\lambda - 1} \frac{\lambda + 1}{\lambda - \beta} \lambda^n - \frac{\beta - 1}{\lambda - 1} \frac{\lambda + 1}{\lambda - \beta} &\leq \frac{\beta + 1}{\beta - \lambda} \beta^n + \frac{\lambda + 1}{\lambda - \beta} \lambda^n \\
    \frac{\beta - 1}{\lambda - 1} \frac{\lambda + 1}{\lambda - \beta} \lambda^n - \frac{\lambda + 1}{\lambda - \beta} \lambda^n - \frac{\beta - 1}{\lambda - 1} \frac{\lambda + 1}{\lambda - \beta} &\leq \frac{\beta + 1}{\beta - \lambda} \\
    (\lambda + 1) \frac{\beta - 1}{1 - \lambda} \lambda^n + (\lambda + 1) \lambda^n - (\lambda + 1) \frac{\beta - 1}{1 - \lambda} &\leq \beta + 1 \\
    (\lambda + 1) \left( \frac{\beta - 1}{1 - \lambda} + 1 \right) \lambda^n - (\lambda + 1) \frac{\beta - 1}{1 - \lambda} &\leq \beta + 1 \\
    (\lambda + 1) \frac{\beta - \lambda}{1 - \lambda} \lambda^n - (\lambda + 1) \frac{\beta - 1}{1 - \lambda} &\leq \beta + 1\,.
\end{align*}
Then it holds true that
\begin{align*}
    (\lambda + 1) \frac{\beta - \lambda}{1 - \lambda} \lambda^n - (\lambda + 1) \frac{\beta - 1}{1 - \lambda} &\leq  (\lambda + 1) \frac{\beta - \lambda}{1 - \lambda} \underbrace{|\lambda|^n}_{\leq 1} - (\lambda + 1) \frac{\beta - 1}{1 - \lambda} \leq \\
    \leq (\lambda + 1) \frac{\beta - \lambda}{1 - \lambda} - (\lambda + 1) \frac{\beta - 1}{1 - \lambda}  &= \lambda + 1 < \beta + 1\,.
\end{align*}

\end{proof}

\begin{corollary}\label{col: SP2_RT}
Let $C_2$ be the class of binary simple Parry infinite words. The repetition threshold and the asymptotic repetition threshold for $C_2$ are equal to each other and satisfy
\begin{equation*}
    \mathrm{RT}(C_2) = \mathrm{RT}^*(C_2) = 2 +\tau\doteq 3.618\,,
\end{equation*}
where $\tau=\frac{1+\sqrt 5}{2}$ is the golden ratio and the (asymptotic) repetition threshold is reached for the Fibonacci infinite word $\uu_\tau$.
\end{corollary}

\begin{proof}
By Theorem~\ref{thm: SP2_CE}, the critical exponent and the asymptotic critical exponent of the binary simple Parry infinite word $\uu_\beta=\uu_\beta(p, q)$ are equal to each other, and both are
\begin{equation*}
    \mathrm{E}(\uu_\beta) = \mathrm{E}^*(\uu_\beta) = p+q+ \frac{p}{\beta - 1} \,.
\end{equation*}
Subsequently, the repetition threshold and the asymptotic repetition threshold for $C_2$ are equal to each other, i.e.,
\begin{equation*}
    \mathrm{RT}(C_2) = \mathrm{RT}^*(C_2) \,.
\end{equation*}

The repetition threshold can be computed as
\begin{equation*}
    \mathrm{RT}(C_2) = \inf\{\mathrm{E}(\uu_\beta) \mid \uu_\beta \text{ is a~binary simple Parry infinite word} \} \,.
\end{equation*}
It holds true that
\begin{equation*}
    1 \leq q \leq p < \beta < p+1 \,,
\end{equation*}
thus the infimum is reached for parameters $p=1$, $q=1$, which corresponds to the Fibonacci word $\uu_\tau$, and is equal to 
\begin{equation*}
    \mathrm{RT}(C_2) = \mathrm{RT}^*(C_2) = 2 + \frac{1}{\tau - 1} =2+\tau\,,
\end{equation*}
where $\tau^2=\tau+1$, i.e., $\tau$ is the golden ratio.
\end{proof}

\subsection{Critical exponent of ternary simple Parry infinite words}

A~{\em ternary simple Parry infinite word} $\uu_\beta = \uu_\beta(p, q, r)$ is a fixed point of the morphism
\begin{equation}
\begin{array}{rcl}
    \varphi(0) &=& 0^p1 \,, \\
    \varphi(1) &=& 0^q2 \,, \\
    \varphi(2) &=& 0^r \,,
\end{array}
\label{eq: SP3_definition}
\end{equation}
where $p, q, r \in \mathbb{N}$, $p \geq q$, $p \geq r\geq 1$. The form is derived from the general case~\eqref{subst1general} and the conditions on parameters come from the Rényi expansion of unity, see Definition~\ref{def:Renyi_rozvoj1}.

\subsubsection{Bispecial factors and return words}\label{SS: SP3_bispecial_factors_return_words}
Similarly as in the binary case, using the method by Klouda~\cite{Klouda2012}, we can describe the structure of all bispecial factors in  $\uu_\beta$. Then, using Lemma~\ref{lem:retwords} and Lemma~\ref{lem:zero_block}, we can determine the structure of all shortest return words to those bispecial factors. Moreover, we can identify the longest bispecial factor to each shortest return word. 


Every bispecial factor in $\uu_\beta$ can be written as
\begin{align*}
    b_{2n}^{(k)} &= \varphi^{2n}(0^k)\varphi^{2n-1}(0^q)\varphi^{2n-2}(0^p)\varphi^{2n-3}(0^q) \cdots \varphi^2(0^p)\varphi(0^q)0^p \,; \\
    b_{2n+1}^{(k)} &= \varphi^{2n+1}(0^k)\varphi^{2n}(0^q)\varphi^{2n-1}(0^p)\varphi^{2n-2}(0^q) \cdots \varphi^2(0^q)\varphi(0^p)0^q \,,
\end{align*}
where $n \in \mathbb{N}$ and $k \in \{1, \dots, p+r-1\}$ (such bispecial factors are generated from the initial bispecial triplet $(\{0,1\}, 0^k, \{0,1\})$), or
\begin{align*}
    \tilde{b}_{2n}^{(k)} &= \varphi^{2n}(0^k)\varphi^{2n-1}(0^p)\varphi^{2n-2}(0^q)\varphi^{2n-3}(0^p) \cdots \varphi^2(0^q)\varphi(0^p)0^q \,; \\
    \tilde{b}_{2n+1}^{(k)} &= \varphi^{2n+1}(0^k)\varphi^{2n}(0^p)\varphi^{2n-1}(0^q)\varphi^{2n-2}(0^p) \cdots \varphi^2(0^p)\varphi(0^q)0^p \,,
\end{align*}
where $n \in \mathbb{N}$ and $k \in \{1, \dots, q\}$ (such bispecial factors are generated from the initial bispecial triplet $(\{0,1\}, 0^k, \{0,2\})$). The shortest return word to the bispecial factors $b_{2n}^{(k)}$, $b_{2n+1}^{(k)}$ and $\tilde{b}_{2n}^{(k)}$, $\tilde{b}_{2n+1}^{(k)}$ is then
\begin{align*}
    r_{2n}^{(k)} &= \tilde{r}_{2n}^{(k)} = \varphi^{2n}(0) \,; \\
    r_{2n+1}^{(k)} &= \tilde{r}_{2n+1}^{(k)} = \varphi^{2n+1}(0) \,.
\end{align*}

Let $(b_n^*)_{n \in \mathbb{N}}$ be the sequence of longest bispecial factors having the shortest return word equal to $r_n^* = \varphi^n(0)$ in $\uu_\beta$. For every $n \in \mathbb{N}$, the longest bispecial factor is
\begin{align*}
    b_{2n}^* &= \varphi^{2n}(0^{p+r-1})\varphi^{2n-1}(0^q)\varphi^{2n-2}(0^p)\varphi^{2n-3}(0^q) \cdots \varphi^2(0^p)\varphi(0^q)0^p \,; \\
    b_{2n+1}^* &= \varphi^{2n+1}(0^{p+r-1})\varphi^{2n}(0^q)\varphi^{2n-1}(0^p)\varphi^{2n-2}(0^q) \cdots \varphi^2(0^q)\varphi(0^p)0^q \,,
\end{align*}
(since $p+r-1 \geq p \geq q$) and its length is
\begin{align*}
    |b_{2n}^*| &= (p+r-1) |\varphi^{2n}(0)| + p \sum_{k=0}^{n-1} |\varphi^{2k}(0)| + q \sum_{k=0}^{n-1} |\varphi^{2k+1}(0)| \,; \\
    |b_{2n+1}^*| &= (p+r-1) |\varphi^{2n+1}(0)| + q \sum_{k=0}^n |\varphi^{2k}(0)| + p \sum_{k=0}^{n-1} |\varphi^{2k+1}(0)| \,.
\end{align*}
For every $n \in \mathbb{N}$, the length of the shortest return word $r_{n}^*$ to the bispecial factor $b_{n}^*$ is
\begin{equation*}
    |r_{n}^*| = |\varphi^{n}(0)|.
\end{equation*}

\subsubsection{Lengths of bispecial factors and return words}\label{sec: ternary lengths}

The Rényi expansion of unity corresponding to the ternary simple Parry infinite word $\uu_\beta$ has the form
\begin{equation*}
    d_\beta(1) = pqr, \ \text{i.e.}, \ 1 = \frac{p}{\beta} + \frac{q}{\beta^2} + \frac{r}{\beta^3}\,.
\end{equation*}

The incidence matrix $M_\varphi= \begin{pmatrix}
        p & q & r \\
        1 & 0 & 0 \\
        0 & 1 & 0
    \end{pmatrix}
$ has the characteristic polynomial
$$p_{M_\varphi}(x)= -x^3 + px^2 +qx + r\,.$$
$M_\varphi$ has three mutually distinct eigenvalues: $\beta>1$ and $\lambda_2, \lambda_3$, where $|\lambda_2|<1$ and $|\lambda_3|<1$, i.e., $|\lambda_2| < \beta$ and $|\lambda_3| < \beta$, see Section~\ref{S: Pisot_Parry}.

Using the Cayley-Hamilton theorem, the matrix $M_\varphi$ is a root of its characteristic polynomial, thus
\begin{equation*}
    M_\varphi^3 = p M_\varphi^2 + q M_\varphi + rI \,.
\end{equation*}

Let us denote $a_n := |\varphi^n(0)|$ for $n \in \mathbb{N}$. Using $|\varphi^n(0)|=\vec 1\hspace{0.02cm}^T M_\varphi^n \vec e_1$, we derive a~recurrence relation for $(a_n)_{n \in \mathbb N}$
\begin{equation*}
    a_{n+3} = p a_{n+2} + q a_{n+1} + r a_n \quad \text{for } n \in \mathbb{N}
\end{equation*}
with initial conditions  $a_0 = 1$, $a_1 = p+1$, $a_2 = p^2+p+q+1$. 
The explicit solution reads
\begin{equation*}
    a_n = A \beta^n + B \lambda_2^n + C \lambda_3^n,
\end{equation*}
where $A, B, C \in \mathbb{C}$. 

Using the notation $a_n$, we can rewrite the length of the longest bispecial factors $b_{2n}^*$ and $b_{2n+1}^*$, and the length of the shortest return word $r_{n}^*$ to the bispecial factor $b_{n}^*$. For every $n \in \mathbb{N}$, we have $|r_{n}^*| = a_{n}$ and
\begin{align*}
    |b_{2n}^*| &= (p+r-1) a_{2n} + p \sum_{k=0}^{n-1} a_{2k} + q \sum_{k=0}^{n-1} a_{2k+1} \,; \\
    |b_{2n+1}^*| &= (p+r-1) a_{2n+1} + q \sum_{k=0}^n a_{2k} + p \sum_{k=0}^{n-1} a_{2k+1} \,.
\end{align*}

\subsubsection{Asymptotic critical exponent and critical exponent}

First, let us compute the limits $$\lim\limits_{n \to +\infty} \frac{|b_{2n}^*|}{|r_{2n}^*|}\quad \text{and} \quad \lim\limits_{n \to +\infty} \frac{|b_{2n+1}^*|}{|r_{2n+1}^*|}\,.$$

\begin{lemma}\label{lem: SP3_limit_bn_rn}
Let $\uu_\beta = \uu_\beta(p, q, r)$ be the ternary simple Parry infinite word defined in~\eqref{eq: SP3_definition}.
Then
\begin{equation*}
    \lim_{n \to +\infty} \frac{|b_{2n}^*|}{|r_{2n}^*|} = \lim_{n \to +\infty} \frac{|b_{2n+1}^*|}{|r_{2n+1}^*|} = p+r-1 + \frac{q \beta + p}{\beta^2 - 1} \,.
\end{equation*}
\end{lemma}

\begin{proof}
We start with the simplification of $\frac{|b_{2n}^*|}{|r_{2n}^*|}$ and $\frac{|b_{2n+1}^*|}{|r_{2n+1}^*|}$. 
{ \allowdisplaybreaks
\begin{align*}
    \frac{|b_{2n}^*|}{|r_{2n}^*|} &=\frac{(p+r-1) a_{2n} + p \sum\limits_{k=0}^{n-1} a_{2k} + q \sum\limits_{k=0}^{n-1} a_{2k+1}}{a_{2n}} = p+r-1 + p \ \frac{\sum\limits_{k=0}^{n-1} a_{2k}}{a_{2n}} + q\ \frac{\sum\limits_{k=0}^{n-1} a_{2k+1}}{a_{2n}}\,; \\
      \frac{|b_{2n+1}^*|}{|r_{2n+1}^*|} &=\frac{(p+r-1) a_{2n+1} + q \sum\limits_{k=0}^{n} a_{2k} + p \sum\limits_{k=0}^{n-1} a_{2k+1}}{a_{2n+1}} = p+r-1 + q \ \frac{\sum\limits_{k=0}^{n} a_{2k}}{a_{2n+1}} + p\ \frac{\sum\limits_{k=0}^{n-1} a_{2k+1}}{a_{2n+1}}\,.
\end{align*}
}
Using the Stolz-Ces\`aro theorem~\footnote{Let $(a_n)_{n \in \mathbb N}, \ (b_n)_{n \in \mathbb N}$ be sequences of real numbers, assume $(b_n)_{n \in \mathbb N}$ is strictly increasing and $\lim\limits_{n \to +\infty} b_n=+\infty$. If $\lim\limits_{n\to +\infty}\frac{a_{n+1}-a_n}{b_{n+1}-b_n}$ exists, then $\lim\limits_{n\to +\infty}\frac{a_{n+1}-a_n}{b_{n+1}-b_n}=\lim\limits_{n \to +\infty}\frac{a_n}{b_n}$.}, we derive

\begin{align*}
    \lim\limits_{n \to +\infty}\frac{|b_{2n}^*|}{|r_{2n}^*|} &= p+r-1 + p \ \lim\limits_{n\to +\infty}\frac{a_{2n}}{a_{2n+2}-a_{2n}} + q\ \lim\limits_{n\to +\infty}\frac{ a_{2n+1}}{a_{2n+2}-a_{2n}}\,; \\
     \lim\limits_{n \to +\infty} \frac{|b_{2n+1}^*|}{|r_{2n+1}^*|} &=p+r-1 + q \ \lim\limits_{n\to +\infty}\frac{a_{2n+2}}{a_{2n+3}-a_{2n+1}} + p\ \lim\limits_{n\to +\infty}\frac{a_{2n+1}}{a_{2n+3}-a_{2n+1}}\,.
\end{align*}
Using the explicit formula for $a_n=A\beta^n+B\lambda_2^n+C\lambda_3^n$ and the inequalities $|\lambda_2| < \beta$, $|\lambda_3| < \beta$ and $\beta > 1$, we get
\begin{equation*}
    \lim_{n \to +\infty} \frac{|b_{2n}^*|}{|r_{2n}^*|} = \lim_{n \to +\infty} \frac{|b_{2n+1}^*|}{|r_{2n+1}^*|} = p+r-1 + \frac{p + q \beta}{\beta^2 - 1}\,.
\end{equation*}
\end{proof}

Now, we can compute the asymptotic critical exponent $\mathrm{E}^*(\uu_\beta)$.

\begin{proposition}\label{thm: SP3_ACE}
Let $\uu_\beta = \uu_\beta(p, q, r)$ be the ternary simple Parry infinite word defined in~\eqref{eq: SP3_definition}. 
The asymptotic critical exponent of $\uu_\beta$ is
\begin{equation*}
    \mathrm{E}^*(\uu_\beta) = p + r + \frac{p + q \beta}{\beta^2 - 1} \,.
\end{equation*}
\end{proposition}

\begin{proof}
By Theorem~\ref{thm:FormulaForE} and Section~\ref{SS: SP3_bispecial_factors_return_words}, the asymptotic critical exponent can be computed as
\begin{equation*}
    \mathrm{E}^*(\uu_\beta) = 1 + \limsup_{n \to +\infty} \frac{|b_n|}{|r_n|} = 1 + \limsup_{n \to +\infty} \frac{|b_n^*|}{|r_n^*|} \,.
\end{equation*}
Subsequently, by Lemma~\ref{lem: SP3_limit_bn_rn}, the asymptotic critical exponent is
\begin{equation*}
    \mathrm{E}^*(\uu_\beta) = 1 + \limsup_{n \to +\infty} \frac{|b_n^*|}{|r_n^*|} = 1 + \lim_{n \to +\infty} \frac{|b_{2n}^*|}{|r_{2n}^*|} = 1 + \lim_{n \to +\infty} \frac{|b_{2n+1}^*|}{|r_{2n+1}^*|} = p + r + \frac{p + q \beta}{\beta^2 - 1} \,.
\end{equation*}
\end{proof}

In the following example, we will show how to derive the critical exponent for a~specific choice of parameters $p, q, r$ and demonstrate that the critical exponent and the asymptotic critical exponent are equal for this choice.
\begin{example}\label{ex: supergolden}
Let us consider a morphism $\varphi$ for $p=1$, $q=0$, $r=1$ defined as
\begin{equation*}
\begin{array}{rcl}
    \varphi(0) &=& 01 \,, \\
    \varphi(1) &=& 2 \,, \\
    \varphi(2) &=& 0 \,.
\end{array}
\end{equation*}

\medskip

\noindent \textbf{Bispecial factors and return words}\\
Using Section~\ref{SS: SP3_bispecial_factors_return_words} and Example~\ref{Ex: BS_triplet},
the sequence $(b_n)_{n\in \mathbb N}$ of all non-empty bispecial factors is of the form
$$b_{2n+1}=\varphi^{2n+1}(0)\varphi^{2n-1}(0)\cdots \varphi(0)\,;$$
$$b_{2n}=\varphi^{2n}(0)\varphi^{2n-2}(0)\cdots \varphi^2(0)0\,.$$
The shortest return word $r_n$ to $b_n$ equals $\varphi^n(0)$ for all $n \in \mathbb{N}$.

We know from Section~\ref{sec: ternary lengths} that $a_n=|\varphi^n(0)|$ satisfies the recurrence relation 
$$a_{n+3}=a_{n+2}+a_n$$
with $a_0=1, \ a_1=2, \ a_2=3$. 

Consequently, 
$|r_n|=a_n$ and $|b_{2n}|=\sum_{k=0}^n a_{2k}$ and $|b_{2n+1}|=\sum_{k=0}^n a_{2k+1}$. 
The explicit solution reads
$$a_n=A\beta^n+B\lambda_2^n+C\lambda_3^n\,,$$
where $\beta, \lambda_2, \lambda_3$ are the roots of the characteristic polynomial $x^3-x^2-1$ and 
$$\begin{array}{rcl}
\beta & \doteq & 1.46557\,;\\
\lambda_2=\overline{\lambda_3}&\doteq &-0.23279+0.79255\ \text{i}\,;\\
A & \doteq & 1.313423\,; \\
 B=\overline{C} &\doteq & -0.15671 - 0.00134\ \text{i}\,.
 \end{array}$$

\noindent \textbf{Asymptotic critical exponent and critical exponent}\\
By Proposition~\ref{thm: SP3_ACE}, the asymptotic critical exponent satisfies $\mathrm{E}^*(\uu_\beta) = 2 + \frac{1}{\beta^2 - 1}$.
In order to show that $\mathrm{E}(\uu_\beta) =\mathrm{E}^*(\uu_\beta)$, we have to prove by Theorem~\ref{thm:FormulaForE} that 
$$\frac{|b_n|}{|r_n|}\leq 1 + \frac{1}{\beta^2 - 1}=\frac{\beta^2}{\beta^2-1}\,.$$
Let us verify the inequality for even indices, the inequality for odd indices may be checked in exactly the same manner. 
\begin{align*}\frac{|b_{2n}|}{|r_{2n}|}=&\frac{\sum_{k=0}^n a_{2k}}{a_{2n}}\\
=&\frac{\sum_{k=0}^n A\beta^{2k}+B\lambda_2^{2k}+C\lambda_3^{2k}}{A\beta^{2n}+B\lambda_2^{2n}+C\lambda_3^{2n}}\\
=&\frac{A\frac{\beta^{2n+2}-1}{\beta^2-1}+B\frac{\lambda_2^{2n+2}-1}{\lambda_2^2-1}+C\frac{\lambda_3^{2n+2}-1}{\lambda_3^2-1}}{A\beta^{2n}+B\lambda_2^{2n}+C\lambda_3^{2n}}\leq \frac{\beta^2}{\beta^2-1}.
\end{align*}
The inequality may be simplified as follows
\begin{align*}A(\beta^{2n+2}-1)+B(\lambda_2^{2n+2}-1)\frac{\beta^2-1}{\lambda_2^2-1}+C(\lambda_3^{2n+2}-1)\frac{\beta^2-1}{\lambda_3^2-1} \leq {A\beta^{2n+2}+B\beta^2\lambda_2^{2n}+C\beta^2\lambda_3^{2n}}\\
B\lambda_2^{2n}\frac{\beta^2-\lambda_2^2}{\lambda_2^2-1}+C\lambda_3^{2n}\frac{\beta^2-\lambda_3^2}{\lambda_3^2-1} \leq A+B\frac{\beta^2-1}{\lambda_2^2-1}+C\frac{\beta^2-1}{\lambda_3^2-1}\,.
\end{align*}
Using the approximate values, we can now estimate both sides.
For the right-hand side, we get
$$A+B\frac{\beta^2-1}{\lambda_2^2-1}+C\frac{\beta^2-1}{\lambda_3^2-1}\doteq 1.53053\,.$$
For the left-hand side, we obtain
$$B\lambda_2^{2n}\frac{\beta^2-\lambda_2^2}{\lambda_2^2-1}+C\lambda_3^{2n}\frac{\beta^2-\lambda_3^2}{\lambda_3^2-1}\leq 2|B|\frac{|\beta^2-\lambda_2^2|}{|\lambda_2^2-1|}\doteq 0.53255\,.$$
This confirms that $\frac{|b_{2n}|}{|r_{2n}|}\leq \frac{\beta^2}{\beta^2-1}$.

Let us summarize that for $\beta$ being the unique real root of the polynomial $x^3-x^2-1$, the ternary simple Parry infinite word $\uu_\beta$ satisfies $$\mathrm{E}(\uu_\beta)=\mathrm{E}^*(\uu_\beta) = 2 + \frac{1}{\beta^2 - 1}\doteq 2.87116\,.$$

\end{example}

\begin{corollary}\label{coro:RTternary}
Let $C_3$ be the class of ternary simple Parry infinite words. The repetition threshold and the asymptotic repetition threshold for $C_3$ are equal to each other and satisfy
\begin{equation*}
    \mathrm{RT}(C_3) = \mathrm{RT}^*(C_3) = 2 +\frac{1}{\beta^2-1} \doteq 2.87116\,,
\end{equation*}
where $\beta\doteq 1.46557$ is the so-called supergolden ratio, the unique real root of the polynomial $x^3-x^2-1$, and the (asymptotic) repetition threshold is reached for the ternary simple Parry infinite word $\uu_\beta$ with parameters $p=r=1, \ q=0$.
\end{corollary}
\begin{proof}
From Proposition~\ref{thm: SP3_ACE} we know that for every ternary simple Parry infinite word $\uu_\beta=\uu_\beta(p,q,r)$
the asymptotic critical exponent equals $p+r+\frac{p + q \beta}{\beta^2 - 1}$. Moreover, since $p\leq \beta <p+1$, as soon as $p\geq 2$, the asymptotic critical exponent exceeds $3.25$. Therefore, the minimum asymptotic critical exponent is reached for $p=1=r$ and $q=0$ or $q=1$. 
If $p=r=q=1$, we have the Tribonacci word and its asymptotic critical exponent exceeds 3. Thus, the minimum asymptotic critical exponent is reached for $p=r=1$ and $q=0$ and $\beta^3=\beta^2+1$. In this case, as shown in Example~\ref{ex: supergolden}, ${\mathrm E}(\uu_\beta)={\mathrm E}^*(\uu_\beta) \doteq 2.87116$. Since  ${\mathrm E}(\uu)\geq {\mathrm E}^*(\uu)$ for each infinite word $\uu$, this confirms that the repetition threshold and the asymptotic repetition threshold are reached for this word $\uu_\beta$.
\end{proof}
\subsection{Critical exponent of confluent simple Parry infinite words}
A {\em confluent simple Parry infinite word} $\uu_\beta = \uu_\beta(t, s)$ is a fixed point of the morphism
\begin{equation}
\begin{array}{rcl}
    \varphi(0) &=& 0^t1 \,, \\
    \varphi(1) &=& 0^t2 \,, \\
    \varphi(2) &=& 0^t3 \,, \\
    &\vdots& \\
    \varphi(m-2) &=& 0^t(m-1) \,, \\
    \varphi(m-1) &=& 0^s \,,
\end{array}
\label{eq: SPconfluent_definition}
\end{equation}
where $m \in \mathbb{N}$, $m \geq 2$, $t, s \in \mathbb{N}$, $1 \leq s \leq t$. Every binary simple Parry infinite word is confluent and the critical exponent and the asymptotic critical exponent in the binary case were determined in Section~\ref{S: SP2_CE}. Therefore, in the remainder of this section, we consider only $m \geq 3$. 

First, we determine the asymptotic critical exponent of any confluent simple Parry infinite word. Second, we show that the critical exponent is equal to the asymptotic critical exponent for every confluent simple Parry infinite word. While the proof relies on the properties of the minimal polynomial of $\beta$ for the ternary case, the proof is based on a thorough application of generating functions for the $m$-ary case with $m\geq 4$. The proof using generating functions works also for $m=3$, however, we present also our original proof for the ternary case for its difference. 

\subsubsection{Bispecial factors and return words}\label{SS: SPconfluent_bispecial_factors_return_words}

Let $(b_n)_{n \in \mathbb{N}}$ be the sequence of all bispecial factors in $\uu_\beta$ ordered by length. For every $n \in \mathbb{N}$, let $r_n$ be the shortest return word to the bispecial factor $b_n$ in $\uu_\beta$.
By Theorem~\ref{thm:FormulaForE}, the (asymptotic) critical exponent can be computed as
\begin{equation*}
    \mathrm{E}^*(\uu_\beta) = 1 + \limsup_{n \to +\infty} \frac{|b_n|}{|r_n|} \quad \text{and} \quad  \mathrm{E}(\uu_\beta) = 1 + \sup_{n \in \mathbb{N}} \frac{|b_n|}{|r_n|} \,.
\end{equation*}

By the method of Klouda~\cite{Klouda2012} described in Section~\ref{S: description_of_BS}, every non-empty bispecial factor in $\uu_\beta$ can be written as
\begin{equation*}
    b_n^{(k)} = \varphi^n(0^k)\varphi^{n-1}(0^t) \cdots \varphi(0^t)0^t \,,
\end{equation*}
where $n \in \mathbb{N}$ and $k \in \{1, \dots, t+s-1\}$. Using Lemma~\ref{lem:retwords} and Lemma~\ref{lem:zero_block}, the shortest return word to the bispecial factor $b_n^{(k)}$ is then
\begin{equation*}
    r_n^{(k)} = \varphi^n(0) \,.
\end{equation*}

Different bispecial factors can have the same shortest return word. Therefore, for every return word, it suffices to consider only the longest bispecial factor to this return word. 
Let $(b_n^*)_{n \in \mathbb{N}}$ be the sequence of longest bispecial factors having the shortest return word equal
to $r_n^* = \varphi^n(0)$ in $\uu_\beta$. For every $n \in \mathbb{N}$, the longest bispecial factor is
\begin{equation*}
    b_n^* = \varphi^n(0^{t+s-1})\varphi^{n-1}(0^t) \cdots \varphi(0^t)0^t \,,
\end{equation*}
and its length equals
\begin{align*}
    |b_n^*| &= (t+s-1) |\varphi^n(0)| + t |\varphi^{n-1}(0)| + \dots + t |\varphi(0)| + t |0| \,.
\end{align*}
For every $n \in \mathbb{N}$, the length of the return word $r_n^*$ to the bispecial factor $b_n^*$ is
\begin{equation*}
    |r_n^*| = |\varphi^n(0)| \,.
\end{equation*}

\subsubsection{Lengths of bispecial factors and return words}\label{SS: SPconfluent_lengths_bispecial_factors_return_words}

The Rényi expansion of unity corresponding to the confluent simple Parry infinite word $\uu_\beta$ has the form
\begin{equation*}
    d_\beta(1) = \underbrace{tt \dots t}_{(m-1)\times}s, \ \text{i.e.}, \  1 = \frac{t}{\beta} + \frac{t}{\beta^2} + \dots + \frac{t}{\beta^{m-1}} + \frac{s}{\beta^m}\,.
\end{equation*}

The incidence matrix $M_\varphi = \begin{pmatrix}
        t & t & \cdots & t & s \\
        1 & 0 & \cdots & 0 & 0 \\
        0 & 1 & \cdots & 0 & 0 \\
        0 & 0 & \cdots & 0 & 0 \\
        \vdots & \vdots & \ddots & \vdots & \vdots \\
        0 & 0 & \cdots & 1 & 0
    \end{pmatrix}$ has the characteristic polynomial 
\begin{align*}
    p_{M_\varphi}(x) &=  (-1)^m \left( x^m - tx^{m-1} - \cdots - tx - s \right) = (-1)^m \left( x^m - tx \frac{x^{m-1} - 1}{x-1} - s \right).
\end{align*}

One eigenvalue of the matrix $M_\varphi$ is the number $\beta$. Let us denote this root of $p_{M_\varphi}$ as $\lambda_1 = \beta$ and the remaining $m-1$ roots by $\lambda_2, \dots, \lambda_m$.
Since $t\geq s$, we can apply the criterion by Brauer from Section~\ref{S: Pisot_Parry} to see that $\beta$ is a Pisot number and $p_{M_\varphi}$ is its minimal polynomial, hence, all roots of $p_{M_\varphi}$ are distinct and $\beta>1$ and $|\lambda_i|<1$ for all $i \in \{2, \dots, m\}$.  

Using Vieta's formulae, it can be shown that
\begin{align*}
    t &= \beta + \lambda_2 + \dots + \lambda_m \,, \\
    s &= (-1)^{m+1} \beta \lambda_2 \dots \lambda_m \,.
\end{align*}
Moreover, it holds that
\begin{align*}
    s < \beta \quad \text{and} \quad t < \beta < t+1 \,.
\end{align*}

Using the Cayley-Hamilton theorem, the matrix $M_\varphi$ is a root of its characteristic polynomial $p_{M_\varphi}$, thus
\begin{equation*}
    M_\varphi^m = t M_\varphi^{m-1} + \dots + t M_\varphi + s I\,.
\end{equation*}

Since $|\varphi^n(0)|=\vec 1\hspace{0.02cm}^T M_\varphi^n \vec e_1$, if we denote $a_n=|\varphi^n(0)|$ for each $n\in \mathbb N$, the following recurrence relation holds



\begin{equation*}
    a_{n+m} = t a_{n+m-1} + t a_{n+m-2} + \dots + t a_{n+1} + s a_n \quad \text{for } n \in \mathbb{N}
\end{equation*}
with initial conditions
\begin{equation*}
    a_{n} = (t+1)^n \quad \text{for } n \in \{0, \dots, m-1\}\,.
\end{equation*}
The explicit solution has the form
\begin{equation}\label{eq: coefficients}
    a_n = C_1 \beta^n + C_2 \lambda_2^n + \dots + C_m \lambda_m^n \quad \text{for } n \in \mathbb{N},
\end{equation}
where $C_1, C_2, \dots, C_m \in \mathbb{C}$.

Using the notation for $a_n$, we can rewrite the length of the longest bispecial factor $b_n^*$ and the length of the shortest return word $r_n^*$ to the bispecial factor $b_n^*$. For every $n \in \mathbb{N}$, we have
\begin{equation*}
    |b_n^*| = (t+s-1) a_n + t a_{n-1} + \dots + t a_1 + t a_0 \quad \text{and} \quad |r_n^*| = a_n \,.
\end{equation*}

\subsubsection{Asymptotic critical exponent}

First, let us compute the limit $$\lim\limits_{n \to +\infty} \frac{|b_n^*|}{|r_n^*|}\,.$$

\begin{lemma}\label{lem: SPconfluent_limit_bn_rn}
Let $\uu_\beta = \uu_\beta(t, s)$ be the confluent simple Parry infinite word defined in~\eqref{eq: SPconfluent_definition}.
Then
\begin{equation*}
    \lim_{n \to +\infty} \frac{|b_n^*|}{|r_n^*|} = t+s-1 + \frac{t}{\beta - 1} \,.
\end{equation*}
\end{lemma}

\begin{proof}
We start with the simplification of $\frac{|b_n^*|}{|r_n^*|}$.
{ \allowdisplaybreaks
\begin{align*}
    \frac{|b_n^*|}{|r_n^*|} &=\frac{(t+s-1) a_n + t a_{n-1} + \dots + t a_1 + t a_0}{a_n} =  t+s-1 + t\ \frac{\sum\limits_{k=0}^{n-1} a_k}{a_n}\,.
\end{align*}
}
Using the Stolz-Ces\`aro theorem, we derive

\begin{align*}
    \lim\limits_{n\to +\infty}\frac{|b_n^*|}{|r_n^*|} &=t+s-1 + t\ \lim\limits_{n\to +\infty}\frac{a_n}{a_{n+1}-a_n}\,.
\end{align*}

Using the explicit formula $a_n = C_1 \beta^n + C_2 \lambda_2^n + \dots + C_m \lambda_m^n$ and the inequalities $|\lambda_i|<\beta$ for all $i \in \{2, \dots, m\}$ and $\beta>1$, we get
\begin{equation*}
    \lim_{n \to +\infty} \frac{|b_n^*|}{|r_n^*|} = t+s-1 + \frac{t}{\beta - 1}\,.
\end{equation*}
\end{proof}

\begin{proposition}
Let $\uu_\beta = \uu_\beta(t, s)$ be the confluent simple Parry infinite word defined in~\eqref{eq: SPconfluent_definition}.
The asymptotic critical exponent of $\uu_\beta$ is
\begin{equation*}
    \mathrm{E}^*(\uu_\beta) = t + s + \frac{t}{\beta - 1} \,,
\end{equation*}
where $\beta$ is the largest root in absolute value of the polynomial $x^m - tx^{m-1} - \cdots - tx - s$.

\end{proposition}

\begin{proof}
By Theorem~\ref{thm:FormulaForE} and Section~\ref{SS: SPconfluent_bispecial_factors_return_words}, the asymptotic critical exponent can be computed as
\begin{equation*}
    \mathrm{E}^*(\uu_\beta) = 1 + \limsup_{n \to +\infty} \frac{|b_n|}{|r_n|} = 1 + \limsup_{n \to +\infty} \frac{|b_n^*|}{|r_n^*|} \,.
\end{equation*}

Subsequently, by Lemma~\ref{lem: SPconfluent_limit_bn_rn}, the asymptotic critical exponent is
\begin{equation*}
    \mathrm{E}^*(\uu_\beta) = 1 + \limsup_{n \to +\infty} \frac{|b_n^*|}{|r_n^*|} = 1 + \lim_{n \to +\infty} \frac{|b_n^*|}{|r_n^*|} = t + s + \frac{t}{\beta - 1} \,.
\end{equation*}    
\end{proof}

\subsubsection{Lengths of bispecial factors and return words revisited}\label{SS: SPconfluent_rewriting_an}

In this section, we rewrite the explicit form of $a_n=|\varphi^n(0)|$ in full precision using the diagonalization of the matrix $M_\varphi$. By Section~\ref{SS: SPconfluent_lengths_bispecial_factors_return_words}, we already know that all eigenvalues of the matrix $M_\varphi$ are simple. Therefore, the right and left eigenvectors corresponding to the eigenvalues of the matrix $M_\varphi$ are linearly independent.

The right eigenvector $\vec{x}_i$ corresponding to the eigenvalue $\lambda_i \in \sigma(M_{\varphi})$, $i \in \{1, \dots, m\}$, is
\begin{equation*}
    \vec{x}_i ^{\hspace{0.03cm} T}= \begin{pmatrix}
        \lambda_i^{m-1}, & \lambda_i^{m-2}, & \cdots, &\lambda_i, & 1
    \end{pmatrix} \,.
\end{equation*}

The left eigenvector $\vec{y}_i^{\hspace{0.03cm} T}$ corresponding to the eigenvalue $\lambda_i \in \sigma(M_{\varphi})$, $i \in \{1, \dots, m\}$, is
\begin{equation*}
    \vec{y}_i^{\hspace{0.03cm} T}= \begin{pmatrix}
        1, & \lambda_i - t, & \lambda_i^2 - t(1 + \lambda_i), &\cdots, & \lambda_i^{m-1} - t(1 + \lambda_i + \dots + \lambda_i^{m-2})
    \end{pmatrix} \,.
\end{equation*}

Then the matrix $M_{\varphi}$ has the form
\begin{equation*}
    M_{\varphi} = XDX^{-1},
\end{equation*}
where the columns of the matrix $X$ are composed of the right eigenvectors $\vec{x}_i$, $i \in \{1, \dots, m\}$, and the rows of the matrix $X^{-1}$ are composed of the suitably normalized left eigenvectors $\vec{y}_i^{\hspace{0.03cm} T}$, $i \in \{1, \dots, m\}$.

Consequently, the general term $a_n$ can be written as
{ \allowdisplaybreaks
\begin{align*}
    a_n &= |\varphi^n(0)| = \vec 1\hspace{0.02cm}^T M_{\varphi}^n \vec{e}_1 = \vec 1\hspace{0.02cm}^T X D^n X^{-1} \vec{e}_1 = \\*
    &= \vec 1\hspace{0.02cm}^T \begin{pmatrix}
        \beta^{m-1} & \lambda_2^{m-1} & \cdots & \lambda_m^{m-1} \\
        \beta^{m-2} & \lambda_2^{m-2} & \cdots & \lambda_m^{m-2} \\
        \vdots & \vdots & \ddots & \vdots \\
        \beta & \lambda_2 & \cdots & \lambda_m \\
        1 & 1 & \cdots & 1
    \end{pmatrix} \begin{pmatrix}
         \beta^n & 0 & \cdots & 0 \\
         0 & \lambda_2^n & \cdots & 0 \\
         \vdots & \vdots & \ddots & \vdots \\
         0 & 0 & \cdots & \lambda_m^n
    \end{pmatrix} \\
    &\quad \begin{pmatrix}
        \frac{1}{A_1} & \frac{\beta - t}{A_1} & \frac{\beta^2 - t(1 + \beta)}{A_1} & \cdots & \frac{\beta^{m-1} - t(1 + \beta + \dots + \beta^{m-2})}{A_1} \\
        \frac{1}{A_2} & \frac{\lambda_2 - t}{A_2} & \frac{\lambda_2^2 - t(1 + \lambda_2)}{A_2} & \cdots & \frac{\lambda_2^{m-1} - t(1 + \lambda_2 + \dots + \lambda_2^{m-2})}{A_2} \\
        \vdots & \vdots & \vdots & \ddots & \vdots \\
        \frac{1}{A_m} & \frac{\lambda_m - t}{A_m} & \frac{\lambda_m^2 - t(1 + \lambda_m)}{A_m} & \cdots & \frac{\lambda_m^{m-1} - t(1 + \lambda_m + \dots + \lambda_m^{m-2})}{A_m}
    \end{pmatrix} \vec{e}_1 = \\
    &= \begin{pmatrix}
        \sum\limits_{k=0}^{m-1} \beta^k & \sum\limits_{k=0}^{m-1} \lambda_2^k & \cdots & \sum\limits_{k=0}^{m-1} \lambda_m^k
    \end{pmatrix} \begin{pmatrix}
         \beta^n & 0 & \cdots & 0 \\
         0 & \lambda_2^n & \cdots & 0 \\
         \vdots & \vdots & \ddots & \vdots \\
         0 & 0 & \cdots & \lambda_m^n
    \end{pmatrix} \begin{pmatrix}
        \frac{1}{A_1} \\
        \frac{1}{A_2}\\
        \vdots \\
        \frac{1}{A_m}
    \end{pmatrix} = \\
    &= \sum_{k=0}^{m-1} \beta^k \frac{\beta^n}{A_1} + \sum_{k=0}^{m-1} \lambda_2^k \frac{\lambda_2^n}{A_2} + \dots + \sum_{k=0}^{m-1} \lambda_m^k \frac{\lambda_m^n}{A_m} = \\*
    &= \frac{\beta^m - 1}{\beta - 1} \frac{\beta^n}{A_1} + \frac{\lambda_2^m - 1}{\lambda_2 - 1} \frac{\lambda_2^n}{A_2} + \dots + \frac{\lambda_m^m - 1}{\lambda_m - 1} \frac{\lambda_m^n}{A_m} \,,
\end{align*}
}
where the constants $A_j$, $j \in \{1, \dots, m\}$, are chosen so that $XX^{-1} = I$, i.e.,
\begin{align*}
    A_j &= \lambda_j^{m-1} + (\lambda_j - t)\lambda_j^{m-2} + (\lambda_j^2 - t(1 + \lambda_j)) \lambda_j^{m-3} + \dots + (\lambda_j^{m-1} - t(1 + \lambda_j + \dots + \lambda_j^{m-2})) = \\
    &= \lambda_j^{m-1} + \lambda_j^{m-1} - t \lambda_j^{m-2} + \lambda_j^{m-1} - t \lambda_j^{m-2} -t \lambda_j^{m-3} + \dots + \\
    &\quad + \lambda_j^{m-1} - t \lambda_j^{m-2} - t \lambda_j^{m-3} - \cdots - t \lambda_j - t = \\
    &= m \lambda_j^{m-1} - t (m-1) \lambda_j^{m-2} - t (m-2) \lambda_j^{m-3} - \cdots - t 2 \lambda_j - t = \\
    &= m \lambda_j^{m-1} - t \sum_{k=0}^{m-2} (k+1) \lambda_j^k \,.
\end{align*}

Let us denote $\tilde{p}_{M_\varphi}$ the characteristic polynomial $p_{M_\varphi}$ without the coefficient $(-1)^m$, i.e.,
\begin{equation*}
    \tilde{p}_{M_\varphi}(x) = x^m - tx^{m-1} - \cdots - tx - s = x^m - tx \frac{x^{m-1} - 1}{x-1} - s \,.
\end{equation*}
The derivative of the polynomial $\tilde{p}_{M_\varphi}$ is
\begin{equation*}
    \tilde{p}'_{M_\varphi}(x) = mx^{m-1} - t(m-1)x^{m-2} - \cdots - t = mx^{m-1} - t \sum_{k=0}^{m-2} (k+1) x^k \,.
\end{equation*}
The roots of the polynomial $\tilde{p}_{M_\varphi}$ are the same as the roots of the characteristic polynomial $p_{M_\varphi}$, i.e., $\lambda_1 = \beta, \lambda_2, \dots, \lambda_m$. Therefore, the polynomial $\tilde{p}_{M_\varphi}$ can be written as
\begin{equation*}
    \tilde{p}_{M_\varphi}(x) = (x - \lambda_1)(x - \lambda_2) \cdots (x - \lambda_m) = \prod_{k=1}^m (x - \lambda_k) \,.
\end{equation*}
Then the derivative of the polynomial $\tilde{p}_{M_\varphi}$ can be written as
\begin{equation*}
    \tilde{p}'_{M_\varphi}(x) = \sum_{\ell=1}^m \frac{(x - \lambda_1)(x - \lambda_2) \cdots (x - \lambda_m)}{x - \lambda_\ell} = \sum_{\ell=1}^m \frac{\prod\limits_{k=1}^m (x - \lambda_k)}{x - \lambda_\ell} = \sum_{\ell=1}^m \frac{\tilde{p}_{M_\varphi}(x)}{x - \lambda_\ell} \,.
\end{equation*}
We will evaluate the derivative of the polynomial $\tilde{p}_{M_\varphi}$ in the points $\lambda_1 = \beta, \lambda_2, \dots, \lambda_m$, thus for every $j \in \{1, \dots, m\}$, it holds true that
\begin{equation*}
    \tilde{p}'_{M_\varphi}(\lambda_j) = m \lambda_j^{m-1} - t \sum_{k=0}^{m-2} (k+1) \lambda_j^k = \prod_{\substack{k=1 \\ k \neq j}}^m (\lambda_j - \lambda_k) \,.
\end{equation*}
Then for every $j \in \{1, \dots, m\}$, the coefficient $A_j$ can be written as
\begin{equation}\label{eq: SPconfluent_Aj}
    A_j = m \lambda_j^{m-1} - t \sum_{k=0}^{m-2} (k+1) \lambda_j^k = \prod_{\substack{k=1 \\ k \neq j}}^m (\lambda_j - \lambda_k) \,.
\end{equation}

For every $j \in \{1, \dots, m\}$, we want to accurately determine the coefficients from~\eqref{eq: coefficients}
\begin{equation}\label{eq: SPconfluent_Bj}
    C_j = \frac{\lambda_j^m - 1}{\lambda_j - 1} \frac{1}{A_j} = \frac{\lambda_j^m - 1}{\lambda_j - 1} \frac{1}{\prod\limits_{\substack{k=1 \\ k \neq j}}^m (\lambda_j - \lambda_k)} \,.
\end{equation}
For every $j \in \{1, \dots, m\}$, the coefficient $C_j$ can also be written as
\begin{align*}
    C_j &= \frac{\lambda_j^m - 1}{\lambda_j - 1} \frac{1}{A_j} = \frac{\lambda_j^m - 1}{\lambda_j - 1} \frac{1}{m \lambda_j^{m-1} - t \sum\limits_{k=0}^{m-2} (k+1) \lambda_j^k} = \frac{\lambda_j^m - 1}{\lambda_j - 1} \frac{1}{m \lambda_j^{m-1} - t \frac{(m-1) \lambda_j^m - m\lambda_j^{m-1} + 1}{(\lambda_j - 1)^2}} = \\
    &= \frac{(\lambda_j^m - 1)(\lambda_j - 1)}{m \lambda_j^{m-1} (\lambda_j - 1)^2 - t ((m-1) \lambda_j^m - m\lambda_j^{m-1} + 1)} \,,
\end{align*}
where we used the following formula
\begin{align*}
    \sum_{k=0}^{m-2} (k+1) x^k &= \left( \sum_{k=0}^{m-2} x^{k+1} \right)' = \left( \frac{x^m - x}{x - 1} \right)' = \frac{(m x^{m-1}-1)(x - 1) - (x^m - x)}{(x - 1)^2} = \\
    &=\frac{(m - 1) x^m - m x^{m-1} + 1}{(x - 1)^2} \,.
\end{align*}

\subsubsection{Critical exponent of ternary confluent simple Parry words}
In this section, we want to show that for ternary confluent simple Parry infinite words, the critical exponent and the asymptotic critical exponent are equal. 
The proof is based on a careful study of the minimal polynomial of $\beta$.
\begin{theorem}
Let $\uu_\beta = \uu_\beta(t, s)$ be the ternary confluent simple Parry infinite word defined in~\eqref{eq: SPconfluent_definition}.
The critical exponent of $\uu_\beta$ is equal to the asymptotic critical exponent of $\uu_\beta$, i.e.,
\begin{equation*}
    \mathrm{E}(\uu_\beta) = \mathrm{E}^*(\uu_\beta) = t + s + \frac{t}{\beta - 1} \,.
\end{equation*}
\end{theorem}

\begin{proof}
By Theorem~\ref{thm:FormulaForE} and Section~\ref{SS: SPconfluent_bispecial_factors_return_words}, the critical exponent can be computed as
\begin{equation*}
    \mathrm{E}(\uu_\beta) = 1 + \sup_{n \in \mathbb{N}} \frac{|b_n|}{|r_n|} = 1 + \sup_{n \in \mathbb{N}} \frac{|b_n^*|}{|r_n^*|} \,.
\end{equation*}

To prove that the critical exponent $\mathrm{E}(\uu_\beta)$ is equal to the asymptotic critical exponent $\mathrm{E}^*(\uu_\beta)$, it has to be shown that for every $n \in \mathbb{N}$, the following inequality holds true
\begin{equation*}
    1 + \frac{|b_n^*|}{|r_n^*|} \leq \mathrm{E}^*(\uu_\beta) = t + s + \frac{t}{\beta - 1} \,.
\end{equation*}
By the proof of Lemma~\ref{lem: SPconfluent_limit_bn_rn}, we already know that
\begin{equation*}
    \frac{|b_n^*|}{|r_n^*|} = t+s-1 + t \ \frac{\sum\limits_{k=0}^{n-1} a_k}{a_n} \,.
\end{equation*}
Hence, it remains to verify that
\begin{equation*}
   \frac{\sum\limits_{k=0}^{n-1} a_k}{a_n} \leq \frac{1}{\beta-1}\quad \text{for all $n\in \mathbb N, \ n \geq 1$} \,.
\end{equation*}
We can rewrite this inequality as
\begin{equation*}
    (\beta - 1) \sum_{k=0}^{n-1} a_k \leq a_n \,.
\end{equation*}
Subsequently, we will substitute the formula for $a_n$ from~\eqref{eq: coefficients} into this inequality
\begin{equation*}
    a_n = C_1 \beta^n + C_2 \lambda_2^n + C_3 \lambda_3^n \,.
\end{equation*}
The inequality transforms into
\begin{align*}
    (\beta - 1) \sum_{k=0}^{n-1} (C_1 \beta^k + C_2 \lambda_2^k + C_3 \lambda_3^k) &\leq C_1 \beta^n + C_2 \lambda_2^n + C_3 \lambda_3^n \\
    (\beta - 1) \left( C_1 \frac{\beta^n - 1}{\beta - 1} + C_2 \frac{\lambda_2^n - 1}{\lambda_2 - 1} + C_3 \frac{\lambda_3^n - 1}{\lambda_3 - 1} \right) &\leq C_1 \beta^n + C_2 \lambda_2^n + C_3 \lambda_3^n \\
    C_1 (\beta^n - 1) + C_2 (\lambda_2^n - 1) \frac{\beta - 1}{\lambda_2 - 1} + C_3 (\lambda_3^n - 1) \frac{\beta - 1}{\lambda_3 - 1} &\leq C_1 \beta^n + C_2 \lambda_2^n + C_3 \lambda_3^n \\
    C_2 \lambda_2^n \left( \frac{\beta - 1}{\lambda_2 - 1} - 1 \right) + C_3 \lambda_3^n \left( \frac{\beta - 1}{\lambda_3 - 1} - 1 \right) &\leq C_1 + C_2 \frac{\beta - 1}{\lambda_2 - 1} + C_3 \frac{\beta - 1}{\lambda_3 - 1} \\
    C_2 (\lambda_2^n - 1) \left( \frac{\beta - 1}{\lambda_2 - 1} - 1 \right) + C_3 (\lambda_3^n - 1) \left( \frac{\beta - 1}{\lambda_3 - 1} - 1 \right) &\leq C_1 + C_2 + C_3 \\
    C_2 (\lambda_2^n - 1) \frac{\beta - \lambda_2}{\lambda_2 - 1} + C_3 (\lambda_3^n - 1) \frac{\beta - \lambda_3}{\lambda_3 - 1} &\leq C_1 + C_2 + C_3 \,.
\end{align*}
Using $C_1 + C_2 + C_3 = a_0=1$, the inequality can be written as
\begin{equation*}
    C_2 (\lambda_2^n - 1) \frac{\beta - \lambda_2}{\lambda_2 - 1} + C_3 (\lambda_3^n - 1) \frac{\beta - \lambda_3}{\lambda_3 - 1} \leq 1 \,.
\end{equation*}
Furthermore, by substituting for $C_2$, $C_3$ from~\eqref{eq: SPconfluent_Bj}, we get
\begin{equation*}
    C_2 \frac{\beta - \lambda_2}{\lambda_2 - 1} =  \frac{\lambda_2^3- 1}{\lambda_2-1} \frac{1}{(\lambda_2 - \beta)(\lambda_2 - \lambda_3)} \frac{\beta - \lambda_2}{\lambda_2 - 1} = \frac{\lambda_2^2 + \lambda_2 + 1}{(\lambda_2 - \lambda_3)(1 - \lambda_2)}\,,
\end{equation*}
and
\begin{equation*}
    C_3 \frac{\beta - \lambda_3}{\lambda_3 - 1} = -\frac{\lambda_3^2 + \lambda_3 + 1}{(\lambda_2 - \lambda_3)(1 - \lambda_3)} \,.
\end{equation*}
Hence, the inequality can be rewritten as
\begin{align*}
    \frac{\lambda_2^2 + \lambda_2 + 1}{(\lambda_2 - \lambda_3)(1 - \lambda_2)} (\lambda_2^n - 1) - \frac{\lambda_3^2 + \lambda_3 + 1}{(\lambda_2 - \lambda_3)(1 - \lambda_3)} (\lambda_3^n - 1) &\leq 1 \\
    \frac{\lambda_2^2 + \lambda_2 + 1}{(\lambda_2 - \lambda_3)(1 - \lambda_2)} \lambda_2^n - \frac{\lambda_3^2 + \lambda_3 + 1}{(\lambda_2 - \lambda_3)(1 - \lambda_3)} \lambda_3^n &\leq \frac{3}{(1 - \lambda_2)(1 - \lambda_3)} \,.
\end{align*}

Denote $$S_n=\frac{\lambda_2^n-\lambda_3^n}{\lambda_2-\lambda_3}\,.$$
Then $S_0=0, \ S_1=1$.
Consequently, the above inequality may be rewritten in terms of $S_n$
\begin{equation}\label{eq: S_n}
S_{n+2}+S_{n+1}+S_n-\lambda_2 \lambda_3 (S_{n+1}+S_n+S_{n-1})\leq 3 \quad \text{for all $n \in \mathbb N, \ n\geq 1$}\,.
\end{equation}

If we prove that $|S_{n+2}+S_{n+1}+S_n|< 1$ for each $n\in \mathbb N$, then the inequality~\eqref{eq: S_n} clearly holds because
$$\begin{array}{l}|S_{n+2}+S_{n+1}+S_n-\lambda_2 \lambda_3 (S_{n+1}+S_n+S_{n-1})| \leq \\ 
\hspace{5cm} \leq  |S_{n+2}+S_{n+1}+S_n|+|\lambda_2||\lambda_3||S_{n+1}+S_n+S_{n-1}|\\
\hspace{5cm} \leq |S_{n+2}+S_{n+1}+S_n|+|S_{n+1}+S_n+S_{n-1}|<2\,,
\end{array}$$
where we used the fact that $|\lambda_2|<1$ and $|\lambda_3|<1$.

It is readily seen that $(S_n)_{n \in \mathbb N}$ satisfies the recurrence relation
$$S_{n+2}=(\lambda_2+\lambda_3)S_{n+1}-\lambda_2\lambda_3 S_{n}\,.$$
Let us examine in more detail the coefficients $\mu=\lambda_2+\lambda_3$ and $\eta=\lambda_2\lambda_3$.
Applying the Vieta's formulae to the polynomial $x^3-tx^2-tx-s=(x-\beta)(x-\lambda_2)(x-\lambda_3)$, we get
$$\begin{array}{rcl}
\mu=\lambda_2+\lambda_3=t-\beta \in (-1, 0), \\
\eta=\lambda_2\lambda_3=\frac{s}{\beta}\in (0,1),\\
\mu+\eta<0,\\
\mu^2>\eta,
\end{array}$$
where the penultimate inequality is obtained if we substitute $x=-1$ to both above expressions of the polynomial and the last inequality follows from the following algebraic manipulations
$$\beta(\beta-t)^2-s=\beta^3-2t\beta^2+t^2\beta-\beta^3+t\beta^2+t\beta=t\beta(t+1-\beta)>0,$$
where we used the fact that $\beta$ is a~positive root of $x^3-tx^2-tx-s$ and $\beta<t+1$.
Consequently, $\mu^2=(\beta-t)^2>\frac{s}{\beta}=\eta$.
We have prepared everything for the proof of the final inequality
$$|S_{n+2}+S_{n+1}+S_n|<1\quad \text{for all $n\in \mathbb N$}\,.$$
Denote $s_n=S_{n+2}+S_{n+1}+S_n$, clearly $(s_n)_{n \in \mathbb N}$ satisfies the same recurrence relation as $(S_n)_{n\in \mathbb N}$, i.e.,  
$$s_{n+2}=\mu s_{n+1}-\eta s_n\,.$$
\begin{itemize}
\item For $n=0$, $$s_0=S_2+S_1+S_0=\lambda_2+\lambda_3+1=\mu+1 \in (0,1)\,.$$
\item For $n=1$, $$\begin{array}{l} s_1=S_3+S_2+S_1=\lambda_2^2+\lambda_2\lambda_3+\lambda_3^2+\lambda_2+\lambda_3+1=\mu^2-\eta+\mu+1\\
\hspace{5 cm} <\mu^2+\mu+1=\mu(\mu+1)+1\in (0,1)\,.
\end{array}$$
\item For $n=2$, $s_2=\mu s_1-\eta s_0<0$, thus
$$|s_2|<-\mu^2(\mu+1)-\mu+\eta(\mu+1)<-\mu^2(\mu+1)-\mu+\mu^2(\mu+1)=-\mu \in (0,1)\,.$$
\item Consider an arbitrary $n\in \mathbb N, \ n\geq 2,$ and assume $|s_k|<1$ for all $k\leq n$. 
Then $$s_{n+1}=\mu s_{n}-\eta s_{n-1}=\mu(\mu s_{n-1}-\eta s_{n-2})-\eta s_{n-1}=(\mu^2-\eta) s_{n-1}-\mu\eta s_{n-2}\,.$$
Since both coefficients $\mu^2-\eta$ and $-\mu\eta$ are positive, we get 
$$|s_{n+1}|\leq (\mu^2-\eta) |s_{n-1}|-\mu\eta |s_{n-2}|<\mu^2-\eta-\mu\eta=\mu^2-\eta(\mu+1)<\mu^2<1\,.$$
\end{itemize}
\end{proof}

\subsubsection{Critical exponent of confluent simple Parry words}
We now proceed to the general case, where the proof of the equality of the critical exponent and the asymptotic critical exponent of each confluent simple Parry infinite word is based on a handy play with generating functions. 
Hence, the aim of this section is to prove the following theorem. 
\begin{theorem}\label{thm: SPconfluent_CE}
Let $\uu_\beta = \uu_\beta(t, s)$ be the confluent simple Parry infinite word defined in~\eqref{eq: SPconfluent_definition}.
The critical exponent of $\uu_\beta$ is equal to the asymptotic critical exponent of $\uu_\beta$, i.e.,
\begin{equation*}
    \mathrm{E}(\uu_\beta) = \mathrm{E}^*(\uu_\beta) = t + s + \frac{t}{\beta - 1} \,,
\end{equation*}
where $\beta$ is the largest root in absolute value of the polynomial $x^m - tx^{m-1} - \cdots - tx - s$.
\end{theorem}

First, let us present four useful lemmata.

\begin{lemma}\label{lem: SPconfluent_lemma1}
Let $\lambda_1 = \beta, \lambda_2, \dots, \lambda_m$ be the roots of the characteristic polynomial
\begin{equation*}
    p_{M_\varphi}(x) = (-1)^m \left( x^m - tx^{m-1} - \cdots - tx - s \right) \,.
\end{equation*}
Then, it holds true that
\begin{equation}\label{eq: SPconfluent_lemma1_eq}
    1 + \sum_{j=2}^m \left( \sum_{\ell=0}^{m-1} \lambda_j^\ell \right) \frac{1}{(1 - \lambda_j) \prod\limits_{\substack{k=2 \\ k \neq j}}^m (\lambda_j - \lambda_k) } = \frac{m}{\prod\limits_{k=2}^m (1 - \lambda_k)} \,.
\end{equation}
\end{lemma}

\begin{proof}
Let us consider the following partial fraction decomposition
\begin{equation*}
    \frac{\sum\limits_{\ell=0}^{m-1} x^\ell}{(x - 1) \prod\limits_{k=2}^m (x - \lambda_k)} = \frac{D_1}{x - 1} + \sum_{j=2}^m \frac{D_j}{x - \lambda_j} \,.
\end{equation*}

The coefficients $D_1, D_2, \dots, D_m$ are given by
\begin{equation*}
    D_1 = \frac{\sum\limits_{\ell=0}^{m-1} 1^\ell}{\prod\limits_{k=2}^m (1 - \lambda_k)} = \frac{m}{\prod\limits_{k=2}^m (1 - \lambda_k)}
\end{equation*}
and
\begin{equation*}
    D_j = \frac{\sum\limits_{\ell=0}^{m-1} \lambda_j^\ell}{(\lambda_j - 1) \prod\limits_{\substack{k=2 \\ k \neq j}}^m (\lambda_j - \lambda_k)} \quad \text{for } j \in \{2, \dots, m\} \,,
\end{equation*}
thus
\begin{equation*}
    -D_j = \frac{\sum\limits_{\ell=0}^{m-1} \lambda_j^\ell}{(1 - \lambda_j)\prod\limits_{\substack{k=2 \\ k \neq j}}^m (\lambda_j - \lambda_k) } \quad \text{for } j \in \{2, \dots, m\} \,.
\end{equation*}
Consequently, Equation~\eqref{eq: SPconfluent_lemma1_eq} is equivalent to the following identity for coefficients $D_1, D_2, \dots, D_m$
\begin{align*}
    1 + \sum_{j=2}^m (-D_j) &= D_1 \\
    1 &= D_1 + \sum_{j=2}^m D_j \,.
\end{align*}

If we multiply the partial fraction decomposition by its denominator, we get that
\begin{equation*}
    \sum_{\ell=0}^{m-1} x^\ell = D_1 \prod_{k=2}^m (x - \lambda_k) + \sum_{j=2}^m D_j (x-1) \prod_{\substack{k=2 \\ k \neq j}}^m (x - \lambda_k) \,.
\end{equation*}
Finally, by comparing the coefficients of $x^{m-1}$ on both sides of the equation, we obtain that
\begin{equation*}
    1 = D_1 + \sum_{j=2}^m D_j \,.
\end{equation*}
\end{proof}

\begin{lemma}\label{lem: SPconfluent_lemma2}
Let $\lambda_1 = \beta, \lambda_2, \dots, \lambda_m$ be the roots of the characteristic polynomial
\begin{equation*}
    p_{M_\varphi}(x) = (-1)^m \left( x^m - tx^{m-1} - \cdots - tx - s \right) \,.
\end{equation*}
Then, it holds true that
\begin{equation}\label{eq: SPconfluent_lemma2_eq}
    \frac{1}{\prod\limits_{k=2}^m (1 - \lambda_k)} = \sum_{j=2}^m \frac{1}{ (1 - \lambda_j) \prod\limits_{\substack{k=2 \\ k \neq j}}^m (\lambda_j - \lambda_k) } \,.
\end{equation}
\end{lemma}

\begin{proof}
Let us consider the following partial fraction decomposition
\begin{equation*}
    \frac{1}{\prod\limits_{k=2}^m (x - \lambda_k)} = \sum_{j=2}^m \frac{D_j}{x - \lambda_j} \,.
\end{equation*}

The coefficients $D_2, \dots, D_m$ are given by
\begin{equation*}
    D_j = \frac{1}{\prod\limits_{\substack{k=2 \\ k \neq j}}^m (\lambda_j - \lambda_k)} \quad \text{for } j \in \{2, \dots, m\} \,.
\end{equation*}

By substituting the coefficients $D_2, \dots, D_m$ into the partial fraction decomposition, we get that
\begin{equation*}
    \frac{1}{\prod\limits_{k=2}^m (x - \lambda_k)} = \sum_{j=2}^m \frac{1}{(x-\lambda_j)\prod\limits_{\substack{k=2 \\ k \neq j}}^m (\lambda_j - \lambda_k)} \,.
\end{equation*}
Finally, by substituting $x=1$ into this equation, we obtain that
\begin{equation*}
    \frac{1}{\prod\limits_{k=2}^m (1 - \lambda_k)} = \sum_{j=2}^m \frac{1}{(1 - \lambda_j) \prod\limits_{\substack{k=2 \\ k \neq j}}^m (\lambda_j - \lambda_k) } \,.
\end{equation*}
\end{proof}

\begin{lemma}\label{lem: SPconfluent_lemma3}
Let $\lambda_1 = \beta, \lambda_2, \dots, \lambda_m$, where $m\geq 3$, be the roots of the characteristic polynomial
\begin{equation*}
    p_{M_\varphi}(x) = (-1)^m \left( x^m - tx^{m-1} - \cdots - tx - s \right) \,.
\end{equation*}
Then, it holds true that
\begin{equation}\label{eq: SPconfluent_lemma3_eq}
    \sum_{j=2}^m \frac{1}{(1 - \lambda_j)\prod\limits_{\substack{k=2 \\ k \neq j}}^m (\lambda_j - \lambda_k) } = \sum_{j=2}^m \frac{\lambda_j}{ (1 - \lambda_j) \prod\limits_{\substack{k=2 \\ k \neq j}}^m (\lambda_j - \lambda_k) } \,.
\end{equation}
\end{lemma}

\begin{proof}
Initially, let us rewrite Equation~\eqref{eq: SPconfluent_lemma3_eq} as
\begin{align*}
    \sum_{j=2}^m \frac{1 - \lambda_j}{(1 - \lambda_j) \prod\limits_{\substack{k=2 \\ k \neq j}}^m (\lambda_j - \lambda_k)  } &= 0 \\
    \sum_{j=2}^m \frac{1}{\prod\limits_{\substack{k=2 \\ k \neq j}}^m (\lambda_j - \lambda_k)} &= 0 \,.
\end{align*}

Let us consider the following partial fraction decomposition
\begin{equation*}
    \frac{1}{\prod\limits_{k=2}^m (x - \lambda_k)} = \sum_{j=2}^m \frac{D_j}{x - \lambda_j} \,.
\end{equation*}

The coefficients $D_2, \dots, D_m$ are given by
\begin{equation*}
    D_j = \frac{1}{\prod\limits_{\substack{k=2 \\ k \neq j}}^m (\lambda_j - \lambda_k)} \quad \text{for } j \in \{2, \dots, m\} \,.
\end{equation*}
Consequently, Equation~\eqref{eq: SPconfluent_lemma3_eq} is equivalent to the following identity for coefficients $D_2, \dots, D_m$
\begin{equation*}
    \sum_{j=2}^m D_j = 0 \,.
\end{equation*}

If we multiply the partial fraction decomposition by its denominator, we get that
\begin{equation*}
    1 = \sum_{j=2}^m D_j \prod_{\substack{k=2 \\ k \neq j}}^m (x - \lambda_k) \,.
\end{equation*}
Finally, by comparing the coefficients of $x^{m-2}$ on both sides of the equation, we obtain that
\begin{equation*}
    0 = \sum_{j=2}^m D_j \,.
\end{equation*}
\end{proof}

\begin{lemma}\label{lem: SPconfluent_lemma4}
Let $\lambda_1 = \beta, \lambda_2, \dots, \lambda_m$ be the roots of the characteristic polynomial
\begin{equation*}
    p_{M_\varphi}(x) = (-1)^m \left( x^m - tx^{m-1} - \cdots - tx - s \right) \,.
\end{equation*}
Then, it holds true that
\begin{equation}\label{eq: SPconfluent_lemma4_eq}
    \frac{1}{\prod\limits_{k=2}^m (1 - \lambda_k y)} = \sum_{j=2}^m \frac{\lambda_j^{m-2}}{ (1 - \lambda_j y)\prod\limits_{\substack{k=2 \\ k \neq j}}^m (\lambda_j - \lambda_k)} \,.
\end{equation}
\end{lemma}

\begin{proof}
Let us consider the following partial fraction decomposition
\begin{equation*}
    \frac{1}{\prod\limits_{k=2}^m (1 - \lambda_k y)} = \sum_{j=2}^m \frac{D_j}{1 - \lambda_j y} \,.
\end{equation*}

The coefficients $D_2, \dots, D_m$ are given by
\begin{equation*}
    D_j = \frac{1}{\prod\limits_{\substack{k=2 \\ k \neq j}}^m (1 - \lambda_k \frac{1}{\lambda_j})} = \frac{1}{\prod\limits_{\substack{k=2 \\ k \neq j}}^m \frac{\lambda_j - \lambda_k}{\lambda_j}} =\frac{\lambda_j^{m-2}}{\prod\limits_{\substack{k=2 \\ k \neq j}}^m (\lambda_j - \lambda_k)} \quad \text{for } j \in \{2, \dots, m\} \,.
\end{equation*}

By substituting the coefficients $D_2, \dots, D_m$ into the partial fraction decomposition, we get that
\begin{equation*}
    \frac{1}{\prod\limits_{k=2}^m (1 - \lambda_k y)} = \sum_{j=2}^m \frac{\lambda_j^{m-2}}{(1 - \lambda_j y)\prod\limits_{\substack{k=2 \\ k \neq j}}^m (\lambda_j - \lambda_k)} \,.
\end{equation*}
\end{proof}

Finally, we can prove that for confluent simple Parry infinite words over an alphabet of any size $m \geq 3$, the critical exponent and the asymptotic critical exponent are equal.

\begin{proof}[Proof of Theorem~\ref{thm: SPconfluent_CE}]

By Theorem~\ref{thm:FormulaForE} and Section~\ref{SS: SPconfluent_bispecial_factors_return_words}, the critical exponent can be computed as
\begin{equation*}
    \mathrm{E}(\uu_\beta) = 1 + \sup_{n \in \mathbb{N}} \frac{|b_n|}{|r_n|} = 1 + \sup_{n \in \mathbb{N}} \frac{|b_n^*|}{|r_n^*|} \,.
\end{equation*}

To prove that the critical exponent $\mathrm{E}(\uu_\beta)$ is equal to the asymptotic critical exponent $\mathrm{E}^*(\uu_\beta)$, it has to be shown that for every $n \in \mathbb{N}$, the following inequality holds true
\begin{equation*}
    1 + \frac{|b_n^*|}{|r_n^*|} \leq \mathrm{E}^*(\uu_\beta) = t + s + \frac{t}{\beta - 1} \,.
\end{equation*}
By the proof of Lemma~\ref{lem: SPconfluent_limit_bn_rn}, we already know that
\begin{equation*}
    \frac{|b_n^*|}{|r_n^*|} = t+s-1 + t \ \frac{\sum\limits_{k=0}^{n-1} a_k}{a_n} \,.
\end{equation*}
Hence, it remains to verify that
\begin{equation*}
   \frac{\sum\limits_{k=0}^{n-1} a_k}{a_n} \leq \frac{1}{\beta-1} \,.
\end{equation*}
We can rewrite this inequality as
\begin{equation*}
    (\beta - 1) \sum_{k=0}^{n-1} a_k \leq a_n \,.
\end{equation*}
Subsequently, we will substitute the formula for $a_n$ from Section~\ref{SS: SPconfluent_rewriting_an} into this inequality
\begin{equation*}
    a_n = C_1 \beta^n + \sum_{j=2}^m C_j \lambda_j^n \,.
\end{equation*}
The inequality is then given by
\begin{align*}
    (\beta - 1) \sum_{k=0}^{n-1} \left( C_1 \beta^k + \sum_{j=2}^m C_j \lambda_j^k \right) &\leq C_1 \beta^n + \sum_{j=2}^m C_j \lambda_j^n \\
    (\beta - 1) \left( C_1 \frac{\beta^n - 1}{\beta - 1} + \sum_{j=2}^m C_j \frac{\lambda_j^n - 1}{\lambda_j - 1} \right) &\leq C_1 \beta^n + \sum_{j=2}^m C_j \lambda_j^n \\
    C_1 (\beta^n - 1) + \sum_{j=2}^m C_j (\lambda_j^n - 1) \frac{\beta - 1}{\lambda_j - 1} &\leq C_1 \beta^n + \sum_{j=2}^m C_j \lambda_j^n \\
    \sum_{j=2}^m C_j \lambda_j^n \left( \frac{\beta - 1}{\lambda_j - 1} - 1 \right) &\leq C_1 + \sum_{j=2}^m C_j \frac{\beta - 1}{\lambda_j - 1} \\
    \sum_{j=2}^m C_j (\lambda_j^n - 1) \left( \frac{\beta - 1}{\lambda_j - 1} - 1 \right) &\leq C_1 + \sum_{j=2}^m C_j \\
    \sum_{j=2}^m C_j (\lambda_j^n - 1) \frac{\beta - \lambda_j}{\lambda_j - 1} &\leq C_1 + \sum_{j=2}^m C_j \,.
\end{align*}
From rewriting of the term $a_n$ in Section~\ref{SS: SPconfluent_rewriting_an}, it follows that
\begin{equation*}
    a_0 = C_1 + \sum_{j=2}^m C_j = 1 \,,
\end{equation*}
thus, the right-hand side of the inequality is equal to 1 and the inequality can be written as
\begin{equation*}
    \sum_{j=2}^m C_j (\lambda_j^n - 1) \frac{\beta - \lambda_j}{\lambda_j - 1} \leq 1 \,.
\end{equation*}
Furthermore, by substituting for $C_j$ and $A_j$, $j \in \{2, \dots, m\}$, from Equation~\eqref{eq: SPconfluent_Bj} and Equation~\eqref{eq: SPconfluent_Aj}, we get that
\begin{align*}
    C_j \frac{\beta - \lambda_j}{\lambda_j - 1} &= \frac{\lambda_j^m - 1}{\lambda_j - 1} \frac{1}{A_j} \frac{\beta - \lambda_j}{\lambda_j - 1} = \frac{\lambda_j^m - 1}{\lambda_j - 1} \frac{1}{\prod\limits_{\substack{k=1 \\ k \neq j}}^m (\lambda_j - \lambda_k)} \frac{\beta - \lambda_j}{\lambda_j - 1} = \\
    &= \left( \sum_{\ell=0}^{m-1} \lambda_j^\ell \right) \frac{1}{\prod\limits_{\substack{k=1 \\ k \neq j}}^m (\lambda_j - \lambda_k)} \frac{\beta - \lambda_j}{\lambda_j - 1} = \left( \sum_{\ell=0}^{m-1} \lambda_j^\ell \right) \frac{1}{(1 - \lambda_j)\prod\limits_{\substack{k=2 \\ k \neq j}}^m (\lambda_j - \lambda_k) } \,,
\end{align*}
thus the inequality can be written as
\begin{align*}
    \sum_{j=2}^m \left( \sum_{\ell=0}^{m-1} \lambda_j^\ell \right) \frac{1}{(1 - \lambda_j)\prod\limits_{\substack{k=2 \\ k \neq j}}^m (\lambda_j - \lambda_k) } (\lambda_j^n - 1) \leq 1 \\
    \sum_{j=2}^m \left( \sum_{\ell=0}^{m-1} \lambda_j^\ell \right) \frac{1}{(1 - \lambda_j) \prod\limits_{\substack{k=2 \\ k \neq j}}^m (\lambda_j - \lambda_k) } \lambda_j^n \leq 1 + \sum_{j=2}^m \left( \sum_{\ell=0}^{m-1} \lambda_j^\ell \right) \frac{1}{(1 - \lambda_j) \prod\limits_{\substack{k=2 \\ k \neq j}}^m (\lambda_j - \lambda_k)} \,.
\end{align*}
Using Lemma~\ref{lem: SPconfluent_lemma1}, the right side of the inequality can be written as
\begin{equation*}
    1 + \sum_{j=2}^m \left( \sum_{\ell=0}^{m-1} \lambda_j^\ell \right) \frac{1}{\left( \prod\limits_{\substack{k=2 \\ k \neq j}}^m (\lambda_j - \lambda_k) \right) (1 - \lambda_j)} = \frac{m}{\prod\limits_{k=2}^m (1 - \lambda_k)} \,,
\end{equation*}
thus the inequality is given by
\begin{equation*}
    \sum_{j=2}^m \left( \sum_{\ell=0}^{m-1} \lambda_j^\ell \right) \frac{1}{(1 - \lambda_j) \prod\limits_{\substack{k=2 \\ k \neq j}}^m (\lambda_j - \lambda_k) } \lambda_j^n \leq \frac{m}{\prod\limits_{k=2}^m (1 - \lambda_k)} \,.
\end{equation*}

Let us rewrite the inequality using geometric series. For every $j \in \{2, \dots, m\}$, it holds true that
\begin{align*}
    \left( \sum_{\ell=0}^{m-1} \lambda_j^\ell \right) \lambda_j^n \frac{1}{1 - \lambda_j} &= \left( \sum_{\ell=0}^{m-1} \lambda_j^{n+\ell} \right) \left( \sum_{k=0}^{+\infty} \lambda_j^k \right) = \\
    &= \lambda_j^n + 2 \lambda_j^{n+1} + \dots + (m-2) \lambda_j^{n+m-3} + (m-1) \lambda_j^{n+m-2} + m \sum_{k=n+m-1}^{+\infty} \lambda_j^k \,.
\end{align*}
Furthermore, by Lemmata~\ref{lem: SPconfluent_lemma2} and~\ref{lem: SPconfluent_lemma3}, it holds true that
\begin{align*}
    \frac{1}{\prod\limits_{k=2}^m (1 - \lambda_k)} &= \sum_{j=2}^m \frac{1}{(1 - \lambda_j) \prod\limits_{\substack{k=2 \\ k \neq j}}^m (\lambda_j - \lambda_k) } = \sum_{j=2}^m \frac{1}{\prod\limits_{\substack{k=2 \\ k \neq j}}^m (\lambda_j - \lambda_k)} \frac{\lambda_j}{1 - \lambda_j} = \\
    &= \sum_{j=2}^m \frac{1}{\prod\limits_{\substack{k=2 \\ k \neq j}}^m (\lambda_j - \lambda_k)} \sum_{k=1}^{+\infty} \lambda_j^k \,.
\end{align*}
Subsequently, the inequality can be written as
\begin{align*}
    \sum_{j=2}^m \frac{1}{\prod\limits_{\substack{k=2 \\ k \neq j}}^m (\lambda_j - \lambda_k)} \left( \lambda_j^n + 2 \lambda_j^{n+1} + \dots + (m-2) \lambda_j^{n+m-3} + (m-1) \lambda_j^{n+m-2} + m \sum_{k=n+m-1}^{+\infty} \lambda_j^k \right) \leq \\
    \leq m \sum_{j=2}^m \frac{1}{\prod\limits_{\substack{k=2 \\ k \neq j}}^m (\lambda_j - \lambda_k)} \sum_{k=1}^{+\infty} \lambda_j^k \,.
\end{align*}

Let us denote
\begin{equation*}
    S_n = \begin{cases}
        \sum\limits_{j=2}^m \frac{1}{\prod\limits_{\substack{k=2 \\ k \neq j}}^m (\lambda_j - \lambda_k)} \lambda_j^{n+m-3} &\text{for } n \in \mathbb{Z}, n \geq 1 \,, \\
        0 &\text{for } n \in \mathbb{Z}, n \leq 0 \,.
    \end{cases}
\end{equation*}
Using this notation, the inequality can be reformulated as
\begin{align*}
    S_{n-m+3} + 2 S_{n-m+4} + \dots + (m-2) S_n + (m-1) S_{n+1} + m \sum_{k=n+2}^{+\infty} S_k &\leq m \sum_{k=4-m}^{+\infty} S_k \\
    S_{n-m+3} + 2 S_{n-m+4} + \dots + (m-2) S_n + (m-1) S_{n+1} + m \sum_{k=n+2}^{+\infty} S_k &\leq m \sum_{k=1}^{+\infty} S_k \\
    m \left( \sum_{k=1}^{+\infty} S_k - \sum_{k=n+2}^{+\infty} S_k \right) - S_{n-m+3} - 2 S_{n-m+4} - \cdots - (m-2) S_n - (m-1) S_{n+1} &\geq 0 \\
    m \sum_{k=1}^{n+1} S_k - S_{n-m+3} - 2 S_{n-m+4} - \cdots - (m-2) S_n - (m-1) S_{n+1} &\geq 0 \\
    m \sum_{k=1}^{n-m+2} S_k + (m-1) S_{n-m+3} + (m-2) S_{n-m+4} + \dots + 2 S_n + S_{n+1} &\geq 0 \,.
\end{align*}

Let us also denote
\begin{equation*}
    F_n = m \sum_{k=1}^{n-m+2} S_k + (m-1) S_{n-m+3} + (m-2) S_{n-m+4} + \dots + 2 S_n + S_{n+1} \quad \text{for } n \in \mathbb{N} \,.
\end{equation*}
We want to prove that $F_n \geq 0$ for every $n \in \mathbb{N}$. We will show this using generating functions. 

First, we will start with modifying the generating function $S(y)$ for $S_n$. Using Lemma~\ref{lem: SPconfluent_lemma4}, this function can (for suitable $y$) be written as
\begin{align*}
    S(y) &= \sum_{n=1}^{+\infty} S_n y^{n-1} = \sum_{n=1}^{+\infty} \left( \sum\limits_{j=2}^m \frac{1}{\prod\limits_{\substack{k=2 \\ k \neq j}}^m (\lambda_j - \lambda_k)} \lambda_j^{n+m-3} \right) y^{n-1} = \\
    &= \sum_{j=2}^m \frac{1}{\prod\limits_{\substack{k=2 \\ k \neq j}}^m (\lambda_j - \lambda_k)} \sum_{n=1}^{+\infty} \lambda_j^{n+m-3} y^{n-1} = \sum_{j=2}^m \frac{1}{\prod\limits_{\substack{k=2 \\ k \neq j}}^m (\lambda_j - \lambda_k)} \lambda_j^{m-2} \sum_{n=0}^{+\infty} (\lambda_j y)^n = \\
    &= \sum_{j=2}^m \frac{1}{\prod\limits_{\substack{k=2 \\ k \neq j}}^m (\lambda_j - \lambda_k)} \frac{\lambda_j^{m-2}}{1 - \lambda_j y} = \frac{1}{\prod\limits_{k=2}^m (1 - \lambda_k y)}\,.
\end{align*}

Next, we want to find the generating function $F(y)$ for $F_n$. This function can (for suitable $y$) be written as
\begin{equation*}
    F(y) = \sum_{n=0}^{+\infty} F_n y^n \,.
\end{equation*}
We will also express this function as a product of the generating function $S(y)$ and a~function $C(y) = \sum\limits_{k=0}^{+\infty} c_k y^k$ with later specified coefficients $c_k$, $k \in \mathbb{N}$, i.e.,
\begin{equation*}
    F(y) = C(y)S(y) = \left( \sum_{k=0}^{+\infty} c_k y^k \right) \left( \sum_{k=0}^{+\infty} S_{k+1} y^k \right) = \sum_{n=0}^{+\infty} \left( \sum_{k=0}^n c_k S_{n-k+1} \right) y^n \,.
\end{equation*}
Since it has to be true that
\begin{align*}
    F_n &= m \sum_{k=1}^{n-m+2} S_k + (m-1) S_{n-m+3} + (m-2) S_{n-m+4} + \dots + 2 S_n + S_{n+1} = \\
    &= \sum_{k=0}^n c_k S_{n-k+1} \quad \text{for every } n \in \mathbb{N} \,,
\end{align*}
the coefficients $c_k$, $k \in \mathbb{N}$, are $c_0 = 1$, $c_1 = 2$, $\dots$, $c_{m-3} = m-2$, $c_{m-2} = m-1$  and $c_k = m$ for $k \in \{m-1, \dots, n\}$. Then the function $C(y)$ has the form
\begin{align*}
    C(y) &= \sum_{k=0}^{+\infty} c_k y^k = 1 + 2y + \dots + (m-2) y^{m-3} + (m-1) y^{m-2} + m \sum_{k=m-1}^{+\infty} y^k = \\
    &= \sum_{k=0}^{+\infty} y^k + \sum_{k=1}^{+\infty} y^k + \dots + \sum_{k=m-3}^{+\infty} y^k + \sum_{k=m-2}^{+\infty} y^k + \sum_{k=m-1}^{+\infty} y^k = \\
    &= \frac{1}{1-y} + \frac{y}{1-y} + \dots + \frac{y^{m-3}}{1-y} + \frac{y^{m-2}}{1-y} + \frac{y^{m-1}}{1-y} = \\
    &= \frac{1 + y + \dots + y^{m-3} + y^{m-2} + y^{m-1}}{1-y} = \frac{\sum\limits_{\ell=0}^{m-1} y^\ell}{1-y} \,.
\end{align*}
Subsequently, the generating function $F(y)$ can be written as
\begin{equation*}
    F(y) = C(y)S(y) = \frac{\sum\limits_{\ell=0}^{m-1} y^\ell}{1-y} \frac{1}{\prod\limits_{k=2}^m (1 - \lambda_k y)} \,.
\end{equation*}
Let us denote the denominator of the generating function $F(y)$ as
\begin{equation*}
    D(y) = (1 - y) \prod_{k=2}^m (1 - \lambda_k y) \,.
\end{equation*}
We will express the product in the denominator $D(y)$ as a sum with later specified coefficients $r_k$, $k \in \{0, \dots, m-1\}$, i.e.,
\begin{equation*}
    \prod_{k=2}^m (1 - \lambda_k y) = \sum_{k=0}^{m-1} r_k y^k \,.
\end{equation*}
In Section~\ref{SS: SPconfluent_rewriting_an}, we denoted $\tilde{p}_{M_\varphi}$ the characteristic polynomial $p_{M_\varphi}$ without the coefficient $(-1)^m$, i.e.,
\begin{equation*}
    \tilde{p}_{M_\varphi}(x) = x^m - tx^{m-1} - \cdots - tx - s = (x - \beta) \prod_{k=2}^m (x - \lambda_k) \,.
\end{equation*}
Using this polynomial, let us denote its reciprocal polynomial $\tilde{p}^*_{M_\varphi}$ as
\begin{align*}
    \tilde{p}^*_{M_\varphi}(y) &= y^m \tilde{p}_{M_\varphi} \left( \frac{1}{y} \right) = 1 - ty - \cdots - ty^{m-1} - sy^m = y^m \left( \frac{1}{y} - \beta \right) \prod_{k=2}^m \left( \frac{1}{y} - \lambda_k \right) = \\
    &= (1 - \beta y) \prod_{k=2}^m (1 - \lambda_k y) \,.
\end{align*}
It holds true that
\begin{align*}
    \tilde{p}^*_{M_\varphi}(y) &= (1 - \beta y) \prod_{k=2}^m (1 - \lambda_k y) = (1 - \beta y) \sum_{k=0}^{m-1} r_k y^k = \\
    &= r_0 + (-\beta r_0 + r_1)y + (-\beta r_1 + r_2)y^2 + \dots + (-\beta r_{m-2} + r_{m-1})y^{m-1} - \beta r_{m-1} y^m \,.
\end{align*}
By comparing the coefficients of the powers of $y$ in the polynomial $\tilde{p}^*_{M_\varphi}(y)$, we obtain
equations for $r_k$, $k \in \{0, \dots, m-1\}$,
\begin{align*}
    1 &= r_0 \,, \\
    -t &= -\beta r_{k-1} + r_k \quad \text{for } k \in \{1, \dots, m-1\} \,, \\
    -s &= -\beta r_{m-1} \,,
\end{align*}
thus
\begin{align*}
    r_0 &= 1 \,, \\
    r_k &= -t + \beta r_{k-1} \quad \text{for } k \in \{1, \dots, m-1\} \,, \\
    r_{m-1} &= \frac{s}{\beta} \,.
\end{align*}
Solving the recurrence for $r_k$, $k \in \{0, \dots, m-1\}$, we get that
\begin{equation*}
    r_k = \beta^k - t \frac{\beta^k - 1}{\beta - 1} \quad \text{for } k \in \{0, \dots, m-1\} \,.
\end{equation*}
We will also express the whole denominator $D(y)$ as a sum with later specified coefficients $h_k$, $k \in \{0, \dots, m\}$, i.e.,
\begin{equation*}
    D(y) = \sum_{k=0}^m (-h_k) y^k \,.
\end{equation*}
It holds true that
\begin{align*}
    D(y) &= (1 - y) \prod_{k=2}^m (1 - \lambda_k y) = (1 - y) \sum_{k=0}^{m-1} r_k y^k = \\
    &= r_0 + (r_1 - r_0)y + (r_2 - r_1)y^2 + \dots + (r_{m-1} - r_{m-2})y^{m-1} - r_{m-1} y^m \,.
\end{align*}
By comparing the coefficients of the powers of $y$ in the denominator $D(y)$, we obtain
equations for $h_k$, $k \in \{0, \dots, m\}$,
\begin{align*}
    -h_0 &= r_0 \,, \\
    -h_k &= r_k - r_{k-1} \quad \text{for } k \in \{1, \dots, m-1\} \,, \\
    -h_m &= -r_{m-1} \,,
\end{align*}
thus
\begin{align*}
    h_0 &= -r_0 = -1 \,, \\
    h_k &= r_{k-1} - r_k = \beta^{k-1} (t+1-\beta) > 0 \quad \text{for } k \in \{1, \dots, m-1\} \,, \\
    h_m &= r_{m-1} = \frac{s}{\beta} > 0 \,,
\end{align*}
where for $k \in \{1, \dots, m-1\}$, it holds that
\begin{align*}
    h_k &= r_{k-1} - r_k = \beta^{k-1} - t \frac{\beta^{k-1} - 1}{\beta - 1} - \beta^k + t \frac{\beta^k - 1}{\beta - 1} = \\
    &= \beta^{k-1} - \beta^k + \frac{t}{\beta - 1} (-\beta^{k-1} + 1 +\beta^k - 1) = \beta^{k-1} - \beta^k + \frac{t}{\beta - 1} \beta^{k-1} (-1 + \beta) = \\
    &= \beta^{k-1} - \beta^k + t \beta^{k-1} = \beta^{k-1} (t+1-\beta) \,.
\end{align*}
The denominator $D(y)$ is then
\begin{equation*}
    D(y) = 1 - \sum_{k=1}^m h_k y^k
\end{equation*}
and the reciprocal of the denominator $D(y)$ is
\begin{equation*}
    \frac{1}{D(y)} = \frac{1}{1 - \sum\limits_{k=1}^m h_k y^k} \,.
\end{equation*}
We will use generating functions again and rewrite the reciprocal of the denominator $D(y)$ as a~function with later specified coefficients $d_n$, $n \in \mathbb{N}$, i.e.,
\begin{equation*}
    \frac{1}{D(y)} = \frac{1}{1 - \sum\limits_{k=1}^m h_k y^k} = \sum_{n=0}^{+\infty} d_n y^n \,.
\end{equation*}
This equation can also be written as
\begin{align*}
    1 &= \left( 1 - \sum_{k=1}^m h_k y^k \right) \left( \sum_{n=0}^{+\infty} d_n y^n \right) = \sum_{n=0}^{+\infty} d_n y^n - \sum_{k=1}^m h_k \left( \sum_{n=0}^{+\infty} d_n y^{n+k} \right) = \\
    &= d_0 + (d_1 - h_1 d_0)y + (d_2 - h_1 d_1 - h_2 d_0)y^2 + \dots + (d_{m-1} - h_1 d_{m-2} - \cdots - h_{m-1} d_0)y^{m-1} + \\
    &\quad + \sum_{n=m}^{+\infty} \left( d_n - \sum_{k=1}^m h_k d_{n-k} \right) y^n = \\
    &= d_0 + \sum_{n=1}^{m-1} \left( d_n - \sum_{k=1}^n h_k d_{n-k} \right) y^n + \sum_{n=m}^{+\infty} \left( d_n - \sum_{k=1}^m h_k d_{n-k} \right) y^n \,.
\end{align*}
By comparing the coefficients of the powers of $y$ on both sides of the equation, we obtain equations for $d_n$, $n \in \mathbb{N}$,
\begin{align*}
    d_0 &= 1 \,, \\
    d_n - \sum_{k=1}^n h_k d_{n-k} &= 0 \quad \text{for } n \in \{1, \dots, m-1\} \,, \\
    d_n - \sum_{k=1}^m h_k d_{n-k} &= 0 \quad \text{for } n \in \mathbb{N}, n \geq m \,,
\end{align*}
thus, all coefficients $d_n$, $n \in \mathbb{N}$, are positive
\begin{align*}
    d_0 &= 1 > 0 \,, \\
    d_n &= \sum_{k=1}^n h_k d_{n-k} > 0 \quad \text{for } n \in \{1, \dots, m-1\} \,, \\
    d_n &= \sum_{k=1}^m h_k d_{n-k} > 0 \quad \text{for } n \in \mathbb{N}, n \geq m \,.
\end{align*}
Subsequently, the generating function $F(y)$ can be written as
\begin{align*}
    F(y) &= \left( \sum_{\ell=0}^{m-1} y^\ell \right) \frac{1}{D(y)} = \left( \sum_{\ell=0}^{m-1} y^\ell \right) \left( \sum_{n=0}^{+\infty} d_n y^n \right) = \\
    &= \sum_{n=0}^{+\infty} d_n y^n + \sum_{n=1}^{+\infty} d_{n-1} y^n + \dots + \sum_{n=m-1}^{+\infty} d_{n-m+1} y^n = \sum_{n=0}^{+\infty} (d_n + d_{n-1} + \dots + d_{n-m+1}) y^n \,,
\end{align*}
where we defined $d_{-1} := 0$, $d_{-2} := 0$, $\dots$, $d_{-m+1} := 0$. Altogether, it holds true that
\begin{equation*}
    F(y) = \sum_{n=0}^{+\infty} F_n y^n = \sum_{n=0}^{+\infty} (d_n + d_{n-1} + \dots + d_{n-m+1}) y^n \,,
\end{equation*}
therefore
\begin{equation*}
    F_n = d_n + d_{n-1} + \dots + d_{n-m+1} \geq 0 \quad \text{for every } n \in \mathbb{N} \,.
\end{equation*}
\end{proof}

\begin{corollary}\label{col: SPconf_RT}
Let $C^{\rm{conf}}_m$ denote the class of $m$-ary confluent simple Parry infinite words defined in~\eqref{eq: SPconfluent_definition}. The repetition threshold and the asymptotic repetition threshold for $C^{\rm{conf}}_m$ are equal to each other, and both are
\begin{equation*}
    \mathrm{RT}(C^{\rm{conf}}_m) = \mathrm{RT}^*(C^{\rm{conf}}_m) = 2 + \frac{1}{\beta - 1} \,,
\end{equation*}
where $\beta$ is the $m$-bonacci number, i.e., the unique positive root of the polynomial $x^m-x^{m-1}-x^{m-2}-\cdots -x-1$. This minimum value is reached for the $m$-bonacci word $\uu_\beta$ corresponding to the parameters $t=s=1$. 
\end{corollary}

\begin{proof}
By Theorem~\ref{thm: SPconfluent_CE}, the critical exponent and the asymptotic critical exponent of $\uu_\beta$ are equal to each other, and both are
\begin{equation*}
    \mathrm{E}(\uu_\beta) = \mathrm{E}^*(\uu_\beta) = t + s + \frac{t}{\beta - 1} \,.
\end{equation*}
Subsequently, the repetition threshold and the asymptotic repetition threshold for $C^{\rm{conf}}_m$ are equal to each other, i.e.,
\begin{equation*}
    \mathrm{RT}(C^{\rm{conf}}_m) = \mathrm{RT}^*(C^{\rm{conf}}_m) \,.
\end{equation*}

The repetition threshold can be computed as
\begin{equation*}
    \mathrm{RT}(C^{\rm{conf}}_m) = \inf\{\mathrm{E}(\uu_\beta) \mid \uu_\beta \text{ is a confluent $m$-ary simple Parry infinite word} \} \,.
\end{equation*}
It holds true that
\begin{equation*}
    1 \leq s \leq t < \beta < t+1 \,,
\end{equation*}
thus the infimum is reached for parameters $t=1$, $s=1$ and is equal to 
\begin{equation*}
    \mathrm{RT}(C^{\rm{conf}}_m) = \mathrm{RT}^*(C^{\rm{conf}}_m) = 2 + \frac{1}{\beta - 1} \,,
\end{equation*}
where $\beta$ is the unique positive root of the polynomial $x^m-x^{m-1}-x^{m-2}-\cdots -x-1$.
\end{proof}

\begin{remark}
The approximate values of $\mathrm{RT}(C^{\rm{conf}}_m)$ for $m\in\{2,3,\dots,7\}$ are given below

{
\renewcommand{\arraystretch}{1.5}
$$\begin{array}{c|c|c|c|c|c|c}
    m &  2 & 3 & 4 & 5 & 6 & 7 \\ 
    \hline 
    \mathrm{RT}(C^{\rm{conf}}_m)
    & 3.618 &  3.191 & 3.078 & 3.035 & 3.017 & 3.008\\ \hline
\end{array}$$
}
It holds that $\lim_{m\to +\infty} \mathrm{RT}(C^{\rm{conf}}_m)=3$.
The repetition threshold for the class of $m$-ary episturmian words and $m$-ary confluent simple Parry infinite words coincides~\cite{DvPe2024}. 
\end{remark}

\section{Open problems}\label{sec: open problems}
We determine the critical exponent and the asymptotic critical exponent for various subclasses of simple Parry infinite words. We start with the binary case, prove that the critical exponent and the asymptotic critical exponent are equal for each binary simple Parry infinite word and determine their common value. In addition, we find the repetition threshold for binary simple Parry infinite words. We continue with the ternary case, where we determine the asymptotic critical exponent for each ternary simple Parry infinite word, prove that the repetition threshold and the asymptotic repetition threshold for ternary simple Parry infinite words are the same and find their common value. Finally, we consider the whole class of confluent simple Parry infinite words. Let us mention as a matter of interest that confluent words are the only rich words in the class of simple Parry infinite words, as shown in~\cite{AmFrMaPe2006}. Recall that an infinite word is {\em rich} if all its factors contain the maximum possible number of distinct palindromic factors. Using a careful study of the minimal polynomial of $\beta$ for ternary confluent words and a thorough application of generating functions for general confluent words, we show that the critical exponent and the asymptotic critical exponent are equal and determine their common value.

Similar results, however under more restrictive assumptions, are also known for non-simple Parry infinite words~\cite{BaKlPe2011}.

Let us mention some problems that remain open. 
One such problem is determining the precise value of the critical exponent for other large subclasses of simple Parry infinite words.
As a first candidate, simple Parry infinite words $\uu_\beta$ that are fixed points of the morphism $\varphi$ from~\eqref{subst1general} satisfying $t_1 \geq t_2 \geq \dots \geq t_{m-1} \geq t_m$ could be studied.
In this case, the corresponding number $\beta$ is a Pisot number and all eigenvalues of the incidence matrix are mutually distinct. Consequently, we can construct a basis consisting of right and left eigenvectors, similarly to the confluent case, which is highly beneficial for determining the lengths of bispecial factors and their shortest return words. 

The repetition threshold of the whole class of simple Parry infinite words is not known. Observing the ternary case, where the repetition threshold and the asymptotic repetition threshold are reached for $\uu_\beta$ with the R\'enyi expansion of unity $d_\beta(1)=101$, and using the knowledge of bispecial factors and return words, we state the following conjecture for the asymptotic repetition threshold.
\begin{conjecture}\label{conj:RT*}
Denote $C_m$ the class of $m$-ary simple Parry infinite words. The asymptotic repetition threshold $\mathrm{RT}^*(C_m)$ satisfies 
\begin{equation*}
    \mathrm{RT}^*(C_m)=2 + \frac{1}{\beta^{m-1} - 1}=\frac{3-\beta}{2-\beta} \,,
\end{equation*}
where $\beta$ is the largest real root in absolute value of the polynomial $x^m-x^{m-1}-1$, and it is reached for the simple Parry infinite word $\uu_\beta$ with the R\'enyi expansion of unity equal to $d_\beta(1)=10^{m-2}1$. 
\end{conjecture}

\begin{remark}
The approximate values of the estimate $K_m=2 + \frac{1}{\beta^{m-1} - 1}$ for the asymptotic repetition threshold of the class of $m$-ary simple Parry infinite words from Conjecture~\ref{conj:RT*}, for $m\in\{2,3,\dots,6\}$, are given below

{
\renewcommand{\arraystretch}{1.5}
$$\begin{array}{c|c|c|c|c|c}
    m &  2 & 3 & 4 & 5 & 6  \\ \hline
    K_m
    & 3.6180339887 &  2.8711567559 & 2.6136256332 & 2.4808627161 & 2.3989908331 \\ \hline
\end{array}$$
}
It holds that $\lim_{m\to +\infty} K_m=2$.
\end{remark}
According to our computer experiments, it seems that the repetition threshold and the asymptotic repetition threshold of the class of simple Parry infinite words are equal to the value from Conjecture~\ref{conj:RT*} for $m=2, 3$ (we have proven this, see Corollary~\ref{col: SP2_RT} and Corollary~\ref{coro:RTternary}) and also for $m=4,5$. 

But for $m=6$, one can check that the word $$x=\varphi^{50}(00)\varphi^{45}(0)\varphi^{40}(0)\cdots \varphi^{10}(0)\varphi^5(0)0$$ is a factor of $\varphi^{50}(0010)$, therefore a factor of $\uu_\beta=\varphi(\uu_\beta)$ with $d_\beta(1)=100001$ and it is a power of $\varphi^{50}(0)$ and $$\frac{|x|}{|\varphi^{50}(0)|}= 2+\frac{186270}{466852}\doteq 2.398991543358> K_6\,,$$ see the table above. Consequently, the critical exponent of $\uu_\beta$ is larger than the asymptotic critical exponent. Thus, for $6$-ary simple Parry infinite words, the repetition threshold is most likely strictly larger than the asymptotic repetition threshold. 

Recently, Rényi numeration systems have been extended to a broader class of Cantor real numeration systems, where numbers are represented using a sequence of bases
$\mathcal{B} = (\beta_n)_{n \in \mathbb{Z}}$ with each $\beta_n > 1$. 
A positive real number is then represented in the form
\begin{equation*}
    \sum_{n=0}^{N-1} a_n \beta_{n-1} \cdots \beta_0 + \sum_{n=1}^{\infty} \frac{a_{-n}}{\beta_{-1} \cdots \beta_{-n}}, \quad \text{where } N \geq 1, a_i \in \mathbb{N}, a_i < \beta_i \,.
\end{equation*}
The Rényi numeration system corresponds to the special case where the base $\mathcal{B}$ is constant. 
A natural analogue of $\beta$-integers, the so-called $\mathcal{B}$-integers, can be defined in this setting.  As shown in the recent work~\cite{ChCiMaPe2025}, Cantor real numeration systems define a substantially larger class of infinite words than the Rényi case. 
When the base $\mathcal{B}$ is taken to be a purely periodic sequence, we call it an
{\em alternate} base. 
In such a case, the infinite word coding distances between consecutive $\mathcal{B}$-integers is fixed by a primitive morphism. 
The critical exponent of such infinite words has been only partially studied in the binary case~\cite{DvMaPe2026}.
Hence, determining its exact value for this class of words coding $\mathcal{B}$-integers remains an open question.

\section*{Acknowledgements}
The second author was supported by Czech Technical University in Prague, through the project SGS26/160/OHK4/3T/14.

\end{document}